\documentclass[11pt,a4paper,reqno]{amsart}
\usepackage[T1]{fontenc}
\usepackage{lmodern,amsmath,amssymb,mathtools,booktabs}
\usepackage[margin=27mm]{geometry}
\usepackage{hyperref}
\usepackage{needspace}
\hypersetup{
  	colorlinks,linkcolor=blue,anchorcolor=blue,citecolor=blue}
\numberwithin{equation}{section}
\newtheorem{thm}{Theorem}[section]
\newtheorem{lem}[thm]{Lemma}
\newtheorem{prop}[thm]{Proposition}
\newtheorem{cor}[thm]{Corollary}
\theoremstyle{definition}
\newtheorem{problem}{Problem}

\theoremstyle{remark}
\newtheorem{rem}[thm]{Remark}
\theoremstyle{plain}
\newcommand{\B}{\mathcal B}
\newcommand{\T}{\mathbb T}
\newcommand{\D}{\mathcal D}
\newcommand{\I}{\mathcal I}
\newcommand{\R}{\mathbb R}
\newcommand{\Z}{\mathbb Z}
\newcommand{\cc}{\mathfrak c}
\newcommand{\N}{\mathbb N}
\newcommand{\F}{\mathbb F_2}
\newcommand{\E}{\mathbb E}
\newcommand{\ind}{\mathbf 1}
\DeclareMathOperator{\ded}{ded}
\DeclareMathOperator{\dist}{dist}
\DeclareMathOperator{\spanop}{span}
\newcommand{\Id}{\mathrm{Id}}
\newcommand{\ideal}[1]{\mathcal I\bigl(#1\bigr)}
\title[Closed operator ideals on classical Banach spaces]{Closed operator ideals on Lebesgue spaces and \(C[0,1]\)}

\author{Gang Cai}
\address[G. Cai]{School of Mathematical Sciences, Chongqing Normal University, Chongqing 401331, China}
\email{caigang-aaaa@163.com}

\author[Longfa Sun]{Longfa Sun}
\address[L. Sun]{School of Mathematics and Physics, North China Electric Power University, Baoding 071003, China}
\email{sun.longfa@ncepu.edu.cn}

\author[Hao Zhang]{Hao Zhang}
\address[H. Zhang]{Instituto de Ciencias Matem\'{a}ticas, Consejo Superior de Investigaciones Cient\'{i}ficas, C/ Nicol\'{a}s Cabrera 13-15, 28049, Madrid, Spain}
\email{hao.zhang@icmat.es}

\author{Yin Zhou}
\address[Y. Zhou]{School of Mathematical Sciences, Chongqing Normal University, Chongqing 401331, China}
\email{zhouyin0330@163.com}

\thanks{
This work is supported by the National Natural Science Foundation of China (Grant No. 12571141), the
Chongqing Talent Support Program (Grant No. cstc2024ycjh-bgzxm0121), and the Fundamental Research Funds for the Central Universities (Grant No. 2025MS178).}

\date{}
\makeatletter
\@ifundefined{subjclassname@2020}{\@namedef{subjclassname@2020}{2020 Mathematics Subject Classification}}{}
\makeatother
\begin{document}
\begin{abstract}
	Fix either real or complex scalars, and let \(\cc=2^{\aleph_0}\). We prove the following results on norm-closed two-sided ideals in algebras of bounded operators:
	\begin{enumerate}
		\item \textbf{Banach-space isomorphism types.}
		For every \(1\le p<\infty\) with \(p\ne2\), the closed ideals of \(\B(L_p[0,1])\) represent exactly \(2^{\cc}\) Banach-space isomorphism types. For \(1<p<\infty\) with \(p\ne2\), we construct two antichains of this cardinality, one consisting of nonzero small ideals and the other of large proper ideals, with pairwise nonisomorphic members in each antichain. For \(p=1\), we construct an antichain of \(2^{\cc}\) nonzero, proper and pairwise nonisomorphic ideals consisting entirely of finitely strictly singular operators. These antichains can be chosen so that no member is isomorphic to a complemented subspace of the ambient operator algebra. This answers Schechtman's question for \(L_p[0,1]\) \cite[Problem~6.8]{S}.
		
		\item \textbf{The counts of endpoint spaces.}
		The numbers of closed ideals in \(\B(L_1[0,1])\),
		\(\B(C[0,1])\) and \(\B(L_\infty[0,1])\) are, respectively,
		\[
		2^{\cc},\qquad 2^{\cc},\qquad 2^{2^{\cc}}.
		\]
		Each count is attained among ideals consisting entirely of finitely strictly singular operators.
		The corresponding numbers of closed principal ideals are \(\cc\), \(\cc\), and \(2^{\cc}\). These results answer Schechtman's question \cite[Problem~6.1]{S}. The closed ideals of \(\B(C[0,1])\) also represent exactly \(2^{\cc}\) Banach-space isomorphism types, even within an antichain of ideals consisting entirely of finitely strictly singular operators.
		
		\item \textbf{Large ideals on \(L_1[0,1]\).}
		Let \(\D\) be the Dunford--Pettis ideal and \(\I_n\) its
		\(n\)th closed power. We prove that the ideals \(\I_n\), \(n\ge1\), form a strictly decreasing sequence of large proper ideals. Each quotient \(\I_n/\I_{n+1}\) contains a contractively complemented isometric copy of \(L_1[0,1]\), and the closed powers remain strictly decreasing modulo the representable operators. Moreover, there is a positive contraction \(R\in\D\) such that
		\[
		\dist\!\left(\sum_{k\ge1}a_kR^k,\I_q\right)
		=\sum_{1\le k<q}|a_k|
		\]
		for every \((a_k)_{k\ge1}\in\ell_1(\N)\) and every integer \(q\ge1\). These results answer Schechtman's question on large ideals \cite[Problem~6.2]{S} and Nasseri's question on higher closed powers \cite{N}.
	\end{enumerate}
\end{abstract}

\maketitle

\tableofcontents

\section{Introduction}\label{sec:intro}

\subsection{Background and previous results}

For a Banach space \(X\), let \(\B(X)\) denote the algebra of bounded linear operators on \(X\), equipped with the operator norm. The study of its closed two-sided ideals is closely related to complemented subspaces of \(X\), factorization of operators and the geometry of classical Banach spaces. Even when a complete description of the ideals is unavailable, determining their number and their Banach-space isomorphism types gives information about the structure of \(\B(X)\).

Throughout the paper, we fix \(\mathbb K=\mathbb R\) or \(\mathbb C\), and all spaces and operators are over \(\mathbb K\). An ideal is always assumed to be a norm-closed two-sided \(\mathbb K\)-linear ideal. We write
\[
X_p=L_p[0,1],\qquad \cc=2^{\aleph_0},
\]
where \([0,1]\) is equipped with Lebesgue measure. Banach-space isomorphisms are bounded \(\mathbb K\)-linear bijections with bounded inverses. We use linear functionals for Banach duals and, for \(1\le p<\infty\), the pairing
\[
\langle f,g\rangle=\int_0^1 f(t)g(t)\,dt,
\qquad \frac1p+\frac1{p'}=1,
\]
with \(p'=\infty\) when \(p=1\). Thus the Banach adjoint is linear in the operator over either scalar field. We use \(\N=\{1,2,\ldots\}\) and \(\omega=\{0,1,2,\ldots\}\).

Calkin \cite{Calkin} proved that the compact operators form the unique nonzero proper closed ideal of \(\B(H)\) when \(H\) is a separable infinite-dimensional complex Hilbert space. The real case follows by complexification.
For \(1<p<\infty\) with \(p\ne2\), Pietsch \cite[Chapter~5]{P} asked whether \(\B(X_p)\) contains uncountably many closed ideals. He also asked how many closed ideals \(\B(X_1)\) contains, at a time when only finitely many were known.

For \(1<p<\infty\) with \(p\ne2\), constructions of complemented subspaces gave the first large families of ideals. Bourgain, Rosenthal and Schechtman \cite{BRS} constructed \(\aleph_1\) pairwise nonisomorphic complemented subspaces of \(X_p\), from which one obtains at least \(\aleph_1\) distinct closed ideals in \(\B(X_p)\). The work of Schlumprecht and Zs\'ak \cite{SZ} on operators between classical sequence spaces subsequently gave the lower bound \(\cc\) in the same range of exponents; see \cite{JS} for the deduction for \(X_p\).

For $1<p<\infty$ with $p\ne2$, Johnson and Schechtman \cite{JS} proved the exact count \(2^{\cc}\). Their proof uses a criterion for separating ideals generated by block operators on spaces with unconditional bases. They apply this criterion to Rosenthal's complemented subspaces of \(X_p\). The construction gives \(2^{\cc}\) large closed ideals and,
after a modification of the operators, \(2^{\cc}\) small closed ideals. Freeman, Schlumprecht and Zs\'ak \cite{FSZ} obtained another proof of the count through their results on operators between sequence spaces.

Here an ideal is called \emph{small} if all its operators are
strictly singular, and \emph{large} otherwise. Recall that an operator is strictly singular if it is bounded below on no infinite-dimensional closed subspace of its domain. Thus an ideal is large precisely when it contains an operator that is bounded below on some infinite-dimensional closed subspace.

However, counting distinct ideals does not determine their Banach-space isomorphism types. By Chernoff's spatiality theorem \cite{Chernoff}, an algebra isomorphism between two nonzero closed ideals of \(\B(X)\) is implemented by conjugation by an invertible operator on \(X\). Such conjugation preserves every two-sided ideal. It follows that distinct closed ideals are nonisomorphic as Banach algebras, as observed by Johnson, Phillips and Schechtman \cite[discussion preceding Corollary~6.7]{S}. See also \cite{JS,TW}. A Banach-space isomorphism need not preserve multiplication, so the corresponding question for linear isomorphisms requires a different argument.

At \(p=1\), Johnson, Pisier and Schechtman \cite{JPS} constructed \(\cc\) small closed ideals by means of systems of characters. Their coefficient operators also give \(\cc\) closed ideals on \(C(\Delta)\), where \(\Delta\) is the Cantor set. Miljutin's isomorphism theorem \cite{Miljutin} then gives the same lower bound for \(\B(C[0,1])\). Their duality argument \cite[Section~4]{JPS} gives \(\cc\) distinct closed ideals in \(\B(L_\infty[0,1])\) by passing to adjoints on \(X_1^*=L_\infty[0,1]\). Pe{\l}czy\'nski's isomorphism \(L_\infty[0,1]\simeq\ell_\infty\) \cite{Pelczynski} transfers this lower bound to \(\B(\ell_\infty)\). For \(L_1[0,1]\) and \(C[0,1]\), the operators in \cite{JPS} already generate \(\cc\) distinct closed principal ideals.

Acuaviva \cite{A} recently announced a construction of
\(2^{\cc}\) closed ideals in \(\B(X_1)\), with details deferred to a subsequent version. Our result on \(X_1\) gives this count within an antichain of pairwise nonisomorphic ideals consisting entirely of finitely strictly singular operators.

The question about large ideals on \(X_1\) has a different history. Let \(\D\) denote the ideal of Dunford--Pettis operators, that is, operators that send weakly null sequences to norm-null sequences. For every integer \(n\ge1\), let
\[
\I_n
=\overline{\spanop
	\{T_1\cdots T_n:T_1,\ldots,T_n\in\D\}}^{\|\cdot\|}.
\]
These are the closed powers of \(\D\), and
\[
\I_1=\D,\qquad
\I_{n+1}\subseteq\I_n\quad(n\ge1).
\]
We write \(\mathcal G\) for the ideal of representable operators on \(X_1\). Its elements have the form
\[
Tf=\int_0^1 f(t)k(t)\,dt,
\]
where \(k\) is an essentially bounded, strongly measurable \(X_1\)-valued function.

On complex \(X_1\), Nasseri \cite{N} proved
\[
\mathcal G\subsetneq\I_2\subsetneq\D,
\]
thus obtaining an additional large proper closed ideal. He also proved that \(\D/\I_2\) contains a contractively complemented isometric copy of \(X_1\) and that \(\D\) has no right approximate identity. The latter result answers a question of Johnson and Schechtman \cite{JSai}.
Working on the circle group \(\T=\R/\Z\), he found a compact strongly independent set \(P\subset\T\) supporting a Rajchman probability measure. For every Rajchman measure \(\nu\) supported on \(P\), convolution by \(\nu\) defines an operator \(C_\nu\) with \(\dist(C_\nu,\I_2)=\|\nu\|\) \cite[Theorem~1.2]{N}. Here a finite measure is Rajchman if its Fourier coefficients tend to zero at infinity.
The proof uses translation averaging and the atomlessness of the conditional measures associated with positive Dunford--Pettis operators.
Nasseri \cite[Section~8]{N} left open whether the closed powers of \(\D/\mathcal G\) continue to decrease strictly after the first inclusion.

\subsection{The problems}

We address the following three questions from Schechtman's
ICM survey \cite{S}.

\begin{problem}[{Schechtman \cite[Problem~6.8]{S}}]
	\label{prob:types}
	For each \(1\le p<\infty\) with \(p\ne2\), how many Banach-space
	isomorphism types occur among the closed ideals of \(\B(X_p)\)?
\end{problem}

\begin{problem}[{Schechtman \cite[Problem~6.1]{S}}]
	\label{prob:counts}
	What is the cardinality of the family of closed ideals in each of
	\[
	\B(L_1[0,1]),\qquad
	\B(C[0,1]),\qquad
	\B(L_\infty[0,1])?
	\]
\end{problem}

\begin{problem}[{Schechtman \cite[Problem~6.2]{S}}]
	\label{prob:large}
	Are there infinitely many large proper closed ideals in \(\B(X_1)\)?
\end{problem}

In Problem~\ref{prob:large}, the requirement that the ideals be proper does not affect the question
of infinitude. The main results in this paper, namely Theorems~\ref{main}, \ref{th:endpoint-counts}, and~\ref{t:main} below, answer Problems~\ref{prob:types}, \ref{prob:counts}, and~\ref{prob:large}, respectively. The results on closed powers also answer the question raised by Nasseri \cite{N}.

\subsection{Main results}
First, we recall some notions. An \emph{antichain} is a family of ideals that are pairwise incomparable under inclusion. An operator \(T\) is \emph{finitely strictly singular} if, for every \(\varepsilon>0\), there is an integer \(n\ge1\) such that every \(n\)-dimensional subspace of its domain contains a unit vector \(x\) for which \(\|Tx\|<\varepsilon\).

To answer Problem~\ref{prob:types} \cite[Problem~6.8]{S}, we construct antichains in which the ideals are pairwise nonisomorphic as Banach spaces.

\begin{thm}\label{main}
	For every \(1\le p<\infty\) with \(p\ne2\), the closed ideals of \(\B(X_p)\) represent exactly \(2^{\cc}\) Banach-space
	isomorphism types. More precisely,
	\begin{enumerate}
		\item\label{part:r}
		For \(1<p<\infty\) with \(p\ne2\), there are two antichains of cardinality \(2^{\cc}\), one consisting of nonzero small ideals and the other of large proper ideals. The members of each antichain are pairwise nonisomorphic as Banach spaces.
		
		\item\label{part:e}
		For \(p=1\), there is an antichain of \(2^{\cc}\) nonzero proper ideals that are pairwise nonisomorphic as Banach spaces. Every operator in these ideals is finitely strictly singular.
	\end{enumerate}
\end{thm}

Since \(X_p\) is separable for \(p<\infty\), an operator on
\(X_p\) is determined by its values on a countable dense set. Hence,
\[
|\B(X_p)|=\cc,
\]
and there are at most \(2^{\cc}\) closed ideals.
Theorem~\ref{main} attains this bound for Banach-space
isomorphism types. Theorem~\ref{th:endpoint-counts} gives the same
number of Banach-space isomorphism types for the closed ideals of
\(\B(C[0,1])\).

The same counting argument also limits how many members of each antichain can embed as complemented subspaces of a given Banach space.

\begin{cor}\label{cor:ambient-embedding}
	Each of the antichains constructed in the proof of Theorem~\ref{main} contains a subfamily of cardinality \(2^{\cc}\), none of whose members is isomorphic to a complemented subspace of \(\B(X_p)\). More generally, let \(\mathcal W\) be a family of fewer than \(2^{\cc}\) Banach spaces, each of cardinality at most \(\cc\). The subfamily can be chosen so that none of its members is isomorphic to a complemented subspace of any \(W\in\mathcal W\).
\end{cor}

The spaces in \(\mathcal W\) need not be separable. We also obtain the small and large antichains of Theorem~\ref{main} in \(\B(Z_p)\), for every \(1<p<\infty\) with \(p\ne2\), where \(Z_p\) is the Rosenthal space described in Section~\ref{sec:refl}.

For the endpoint spaces in Problem~\ref{prob:counts} \cite[Problem~6.1]{S}, let \(N(X)\) denote the number of closed ideals of \(\B(X)\), and let \(P(X)\) denote the number of closed principal ideals. Here a \emph{closed principal ideal} means the norm-closed two-sided ideal generated by one operator:
\[
\ideal{\{T\}}
=\overline{\spanop
	\{ATB:A,B\in\B(X)\}}^{\|\cdot\|}.
\]

We determine both counts at each endpoint. For \(C[0,1]\) we also count the Banach-space isomorphism types, answering the analogue of Schechtman's Problem~6.8 \cite{S}.

\begin{thm}\label{th:endpoint-counts}
	The following equalities hold:
	\[
	\begin{array}{c|cc}
		X & N(X) & P(X)\\ \hline
		L_1[0,1]      & 2^{\cc}     & \cc\\
		C[0,1]        & 2^{\cc}     & \cc\\
		L_\infty[0,1] & 2^{2^{\cc}} & 2^{\cc}
	\end{array}
	\]
	In all three cases, the value of \(N(X)\) is attained among
	ideals consisting entirely of finitely strictly singular operators. The closed ideals of \(\B(C[0,1])\) represent exactly \(2^{\cc}\) Banach-space isomorphism types. Among the ideals consisting entirely of finitely strictly singular operators, there is an antichain of this cardinality whose members are nonzero, proper and pairwise nonisomorphic as Banach spaces.
\end{thm}

The equality \(N(X_1)=2^{\cc}\) follows from Theorem~\ref{main}. For the two separable spaces, the equalities \(P(X)=\cc\) follow from \cite{JPS} and the bound \(|\B(X)|=\cc\). At the nonseparable endpoint,
\[
|\B(L_\infty[0,1])|\le 2^{\cc},
\]
so the values in Theorem~\ref{th:endpoint-counts} are also the largest permitted by the cardinality of the operator algebra.

For Problem~\ref{prob:large} \cite[Problem~6.2]{S}, we turn to the closed powers of the Dunford--Pettis ideal on \(X_1\).

\begin{thm}\label{t:main}
	There is a positive contraction \(R\in\D\) such that, for every integer \(n\ge1\),
	\[
	R^n\in\I_n,\qquad
	\|R^n\|=\dist(R^n,\I_{n+1})=1.
	\]
	The ideals \(\I_n\), \(n\ge1\), form a strictly decreasing
	sequence of large proper closed two-sided ideals of \(\B(X_1)\):
	\[
	\D=\I_1\supsetneq\I_2\supsetneq\I_3\supsetneq\cdots.
	\]
\end{thm}

Thus a single operator distinguishes all successive closed powers. Their largeness follows from the existence of a projection \(E\in\D\) onto a copy of \(\ell_1\): the identity \(E^n=E\) implies that \(E\in\I_n\) for every \(n\ge1\).

Moreover, we prove three further statements about these ideals. First, for every integer \(n\ge1\), \(\I_n/\I_{n+1}\) contains a contractively complemented isometric copy of \(X_1\).
This extends Nasseri's result for \(n=1\) over the complex field
\cite{N} to all \(n\ge1\), over either scalar field.

Second, Nasseri identified the closed square of \(\D/\mathcal G\) with \(\I_2/\mathcal G\) on complex \(X_1\) and proved that it is proper in \(\D/\mathcal G\) \cite{N}. For each \(n\ge1\), we show that \(\mathcal G\subseteq\I_n\) and that the \(n\)th closed power of \(\D/\mathcal G\) is \(\I_n/\mathcal G\). These quotient ideals decrease strictly with \(n\), and the image of \(R^n\) has distance one from \(\I_{n+1}/\mathcal G\). This answers Nasseri's question on higher closed powers \cite{N}.

Third, for his Rajchman probability measure with mutually singular convolution powers, Ohrysko identified the closed unital algebra generated by its convolution operator isometrically with \(\ell_1(\omega)\) \cite{Ohrysko}.
Here we compute the distance of every absolutely summable series in \(R\) to each closed ideal \(\I_q\). For
\[
a=(a_k)_{k\ge1}\in\ell_1(\N),\qquad T_a=\sum_{k\ge1}a_kR^k,
\]
the series converges absolutely in operator norm, and
\[
\dist(T_a,\I_q)=\sum_{1\le k<q}|a_k|, \qquad \ q\ge1.
\]
Since \(\dist(T_a,\I_q)\le\|T_a\|\le\sum_{k\ge1}|a_k|\), letting \(q\to\infty\) gives \(\|T_a\|=\sum_{k\ge1}|a_k|\).
Thus the map \(a\longmapsto T_a\) is an isometric algebra isomorphism from \(\ell_1(\N)\), with convolution on the positive integers, onto
\[
\overline{\spanop\{R^k:k\ge1\}}.
\]
Its image intersects \(\I_q\) precisely in the image of the sequences supported on \(\{q,q+1,\ldots\}\).

The constructions also give chains of pairwise nonisomorphic ideals. For \(X=X_p\), \(1\le p<\infty\) with \(p\ne2\), and for \(X=C[0,1]\), we obtain inclusion chains of cardinality strictly greater than \(\cc\), consisting of nonzero proper ideals that are pairwise nonisomorphic as Banach spaces. In the families considered in Appendix~\ref{sec:chains}, the supremum of the cardinalities of such chains is \(\ded(\cc)\), the supremum of the numbers of initial segments of linear orders of cardinality \(\cc\). For these separable spaces \(X\), every strictly increasing well-ordered chain of closed ideals in \(\B(X)\) has cardinality at most \(\cc\). The larger chains constructed here show that the bound \(\cc\) stated for arbitrary inclusion chains in \cite{JS} and \cite{S} requires an order hypothesis.

\subsection{Outline of the proofs}

The proof of Theorem~\ref{main} begins with a criterion for counting Banach-space isomorphism types. The generators satisfy an upper \(c_0\)-estimate modulo a common separable subspace, and membership in the generated ideals determines the corresponding sets of indices. These properties imply that each isomorphism class contains at most \(\cc\) members of the constructed family. The same argument proves Corollary~\ref{cor:ambient-embedding}. For \(1<p<\infty\) with \(p\ne2\), we apply the criterion to the block operators of Johnson and Schechtman \cite{JS}, using duality when \(p>2\). At \(p=1\), we construct Walsh operators and prove an exact distance formula for the ideals they generate. An argument using adjoints and the absolutely continuous part of a measure gives the corresponding result on \(C[0,1]\).

For \(L_\infty[0,1]\), we construct \(2^{\cc}\) Rademacher
coefficient operators on \(\ell_\infty=C(\beta\omega)\), indexed by free ultrafilters on \(\omega\). We distinguish the operators by the measures defining their coefficients. A construction on a binary tree, together with estimates for product noise operators, proves that each generator is at distance one from the closed ideal
generated by all the others. Taking subfamilies and then passing to a complemented copy of \(\ell_\infty\) in \(L_\infty[0,1]\) gives the required counts.

For Theorem~\ref{t:main}, we use a Rajchman probability measure on a compact strongly independent set \(P\subset\T\), obtained from Varopoulos's construction \cite{V} in the positive-measure form given by Ghandehari \cite{G}.
Nasseri \cite{N} used translation averaging to associate to each operator on \(L_1(\T)\) a measure on \(\T\) by a linear contraction \(\sigma:\B(L_1(\T))\to M(\T)\).
For a product of \(r\) positive Dunford--Pettis operators, we represent this measure using a path with coordinates \(x_0,\ldots,x_r\). We prove that the event \(x_0-x_r\in nP\) has path measure zero whenever \(1\le n<r\), where \(nP\) is the sum of \(n\) copies of \(P\).
Bourgain \cite{BourgainDP} proved that the Dunford--Pettis operators on real \(L_1\) form a solid sublattice, and Liu \cite{L} proved the stronger band property.
Thus every real Dunford--Pettis operator is a difference of two positive Dunford--Pettis operators. Applying this decomposition to real and imaginary parts gives the complex case.
This extends Nasseri's two-factor vanishing result \cite{N} to \(\sigma(T_1\cdots T_r)|_{nP}=0\) for arbitrary \(T_1,\ldots,T_r\in\D\) whenever \(1\le n<r\). This yields the distance formulas and the complemented copies of \(X_1\) in the successive quotients.

\subsection{Organization of the paper}

The paper is organized as follows. In Section~\ref{sec:types}, we establish a criterion for counting Banach-space isomorphism types and apply it to the reflexive Lebesgue spaces and the Walsh operators on \(L_1[0,1]\), proving Theorem~\ref{main} and Corollary~\ref{cor:ambient-embedding}. Section~\ref{sec:endpoints} proves Theorem~\ref{th:endpoint-counts}, which gives the exact numbers of closed ideals and closed principal ideals on the endpoint spaces. In Section~\ref{sec:large-endpoint}, we prove Theorem~\ref{t:main} on the closed powers of the Dunford--Pettis ideal. We also prove Corollaries~\ref{c:quotient}, \ref{cor:representable-powers} and~\ref{cor:power-series-distance}, concerning the successive quotients, the closed powers modulo \(\mathcal G\), and the distances of power series in \(R\) to \(\I_q\), respectively. Appendix~\ref{sec:chains} proves Proposition~\ref{prop:chains} on chains of pairwise nonisomorphic ideals. Moreover, Remark~\ref{rem:chainsup} identifies the supremum of their cardinalities in the constructed families as \(\ded(\cc)\).

\bigskip

\section{Banach-space isomorphism types of ideals}\label{sec:types}

For \(1<p<\infty\) with \(p\ne2\), Johnson and Schechtman's separated block operators distinguish ideals by the generators they contain \cite{JS}. A linear isomorphism between two ideals need not carry the chosen generators of one ideal to the chosen generators of the other. To count isomorphism types we
therefore need to compare maps between the ideals. We give a criterion that applies both to the reflexive block construction and to the Walsh operators on \(X_1\).

\subsection{A criterion for counting isomorphism types}\label{sec:count}

Let \(D\) be a separable closed subspace of a Banach space \(E\), and
let \((x_\gamma)_{\gamma\in\Gamma}\) be a family of vectors in \(E\)
with \(|\Gamma|=\cc\). Assume that there is a constant \(M\ge0\) such
that for every nonempty finite subset \(F\subseteq\Gamma\) and every
choice of scalars \((a_\gamma)_{\gamma\in F}\),
\begin{equation}\label{eq:upper}
 \dist\left(\sum_{\gamma\in F}a_\gamma x_\gamma,D\right)
 \leq M\max_{\gamma\in F}|a_\gamma|.
\end{equation}
A family of linear functionals \emph{separates points} if the only
vector annihilated by every member of the family is zero.

We first use \eqref{eq:upper} to control how many of the vectors \(x_\gamma\) can have nonzero image under a map that vanishes on \(D\).

\begin{lem}\label{sparse}
Let \(Y\) be a closed subspace of \(E\) containing \(D\), and let
\(R:Y\to W\) be a bounded linear operator with \(R|_D=0\). If \(W^*\)
contains a countable family of functionals that separates points of
\(W\), then \(Rx_\gamma=0\) for all but countably many indices
\(\gamma\) for which \(x_\gamma\in Y\).
\end{lem}
\begin{proof}
Fix \(w^*\in W^*\) and put \(\Gamma_Y=\{\gamma\in\Gamma:x_\gamma\in Y\}\).
For every nonempty finite subset \(F\subseteq\Gamma_Y\), choose scalars
\(a_\gamma\) of modulus one such that
\(a_\gamma w^*(Rx_\gamma)=|w^*(Rx_\gamma)|\). As \(R\) vanishes on
\(D\), \eqref{eq:upper} gives
\[
 \sum_{\gamma\in F}|w^*(Rx_\gamma)|
 \leq \|w^*\|\,\|R\|\,
 \dist\left(\sum_{\gamma\in F}a_\gamma x_\gamma,D\right)
 \leq M\|w^*\|\,\|R\|.
\]
For \(n\ge1\) put \(F_n(w^*)=\{\gamma\in\Gamma_Y:|w^*(Rx_\gamma)|>1/n\}\).
The estimate gives \(|F_n(w^*)|\le nM\|w^*\|\|R\|\). For a countable
separating family \((w_j^*)_{j\ge1}\),
\[
 \{\gamma\in\Gamma_Y:Rx_\gamma\ne0\}
 =\bigcup_{j,n\ge1}F_n(w_j^*) .
\]
This is a countable union of finite sets.
\end{proof}

Suppose that the spaces under comparison satisfy the membership criterion \eqref{eq:membership} below and embed as complemented subspaces of a single space \(W\) of cardinality at most \(\cc\). Since \(D\) is separable, the embeddings have at most \(\cc\) distinct restrictions to \(D\). Within each such class, composing one embedding with a left inverse for another gives a comparison map that agrees with the identity on \(D\). Lemma~\ref{sparse} then shows that the two index sets differ on at most countably many generators.

\begin{prop}\label{count}
Assume that \eqref{eq:upper} holds and that \(E^*\) contains a countable family of functionals that separates points of \(E\). Let \((Y_{\mathcal A})_{\mathcal A\in\mathfrak F}\) be a family of closed subspaces of \(E\) indexed by \(\mathfrak F\subseteq\mathcal P(\Gamma)\). Suppose that for every \(\mathcal A\in\mathfrak F\) and every \(\gamma\in\Gamma\),
\begin{equation}\label{eq:membership}
 D\subseteq Y_{\mathcal A},\qquad
 x_\gamma\in Y_{\mathcal A}\ \Longleftrightarrow\ \gamma\in\mathcal A .
\end{equation}
For each Banach space \(W\) with \(|W|\leq\cc\), at most \(\cc\) of the spaces \(Y_{\mathcal A}\) are isomorphic to complemented subspaces of \(W\). In particular, each isomorphism class contains at most \(\cc\) members of the family.
\end{prop}
\begin{proof}
Let \(\mathfrak F_W\) consist of the indices for which \(Y_{\mathcal A}\) is isomorphic to a complemented subspace of \(W\). For each \(\mathcal A\in\mathfrak F_W\), choose bounded maps \(v_{\mathcal A}:Y_{\mathcal A}\to W\) and \(u_{\mathcal A}:W\to Y_{\mathcal A}\) with \(u_{\mathcal A}v_{\mathcal A}=\Id\). Evaluation on a countable dense subset of \(D\) gives
\[
 \big|\{v_{\mathcal A}|_D:\mathcal A\in\mathfrak F_W\}\big|
 \le |W|^{\aleph_0}\le\cc .
\]
Suppose \(v_{\mathcal A}|_D=v_{\mathcal B}|_D\). Define
\(R:Y_{\mathcal A}\to E\) by \(Rx=u_{\mathcal B}v_{\mathcal A}x-x\). Then \(R|_D=0\), and \eqref{eq:membership} gives
\[
 \mathcal A\setminus\mathcal B
 \subseteq\{\gamma\in\mathcal A:Rx_\gamma\ne0\},
\]
since \(Rx_\gamma=0\) implies \(x_\gamma=u_{\mathcal B}v_{\mathcal A}x_\gamma\in Y_{\mathcal B}\). Lemma~\ref{sparse}, applied in both orders, yields
\(\lvert\mathcal A\triangle\mathcal B\rvert\le\aleph_0\).

For each restriction, choose one representative \(\mathcal B\). Among the indices with this restriction, the map \(\mathcal A\mapsto\mathcal A\triangle\mathcal B\) is injective, with at most \(|\Gamma|^{\aleph_0}=\cc\) possible values. Hence \(|\mathfrak F_W|\le\cc\cdot\cc=\cc\). For the last assertion, let \((f_j)_{j\ge1}\subseteq E^*\) separate points. The map \(x\mapsto(f_j(x))_{j\ge1}\) injects \(E\) into \(\mathbb K^{\mathbb N}\), so \(|E|\le\cc\). Taking \(W\) to be one member of the isomorphism class now gives the assertion.
\end{proof}

For a Banach space \(X\) and a family \(\mathcal T\subseteq\B(X)\), let \(\ideal{\mathcal T}\) denote the closed two-sided ideal generated by \(\mathcal T\). Thus \(\ideal{\mathcal T}=\overline{\spanop}\{LTR:T\in\mathcal T,\ L,R\in\B(X)\}\). For block operators, separation gives \eqref{eq:membership}, and almost disjointness and unconditionality give \eqref{eq:upper}.

\begin{cor}\label{blockcriterion}
Let \(X\) be a separable Banach space and let \(Z\) be a Banach space with an unconditional Schauder basis. Choose pairwise disjoint finite coordinate sets \(B_k\), \(k\in\N\). For each subset \(A\subseteq\N\), let \(P_A\) be the coordinate projection onto the coordinates in
\(\bigcup_{k\in A} B_k\). Let \(V:X\to Z\) and \(U:Z\to X\) be bounded linear operators. Let \(\Gamma\) be an almost disjoint family of \(\cc\) infinite subsets of \(\N\), meaning that \(\alpha\cap\beta\) is finite for distinct \(\alpha,\beta\in\Gamma\). Set \(x_\alpha=UP_\alpha V\) for \(\alpha\in\Gamma\). Assume that these operators satisfy the separation condition
\begin{equation}\label{eq:separated}
 x_\alpha\notin
 \ideal{\{x_\beta:\beta\in\Gamma\setminus\{\alpha\}\}}
 \qquad(\alpha\in\Gamma).
\end{equation}
The family of closed ideals generated by subfamilies of these operators contains an antichain of \(2^\cc\) nonzero proper ideals that are pairwise nonisomorphic as Banach spaces.
\end{cor}
\begin{proof}
Since \(X\) is separable, \(E=\B(X)\) has cardinality at most \(\cc\). Choose a dense sequence \((z_n)\) in the unit sphere of \(X\). By the Hahn--Banach theorem, choose \(f_n\in X^*\) with \(\|f_n\|=f_n(z_n)=1\). For \(\|x\|=1\), the inequality \(|f_n(x)|\ge1-\|x-z_n\|\) gives \(\sup_n|f_n(x)|=1\). If \(T\ne0\), some \(Tz_n\ne0\) by
continuity, and some \(f_m(Tz_n)\ne0\) by this norming property. The countable family \(T\mapsto f_m(Tz_n)\) therefore separates points of \(E\).

Put \(d_k=UP_{\{k\}}V\) and \(D=\overline{\spanop}\{d_k:k\in\N\}\). For each nonempty subset \(\mathcal A\subseteq\Gamma\), put \(I_{\mathcal A}=\ideal{\{x_\alpha:\alpha\in\mathcal A\}}\). By \eqref{eq:separated}, each generator is nonzero, so \(I_{\mathcal A}\ne\{0\}\). Choose \(S\in I_{\mathcal A}\), \(u\in X\) and \(g\in X^*\) with \(g(Su)=1\). Writing \((y\otimes f)x=f(x)y\), we have
\[
 y\otimes f=(y\otimes g)S(u\otimes f)\in I_{\mathcal A}
 \qquad(y\in X,\ f\in X^*).
\]
Hence \(I_{\mathcal A}\) contains every finite-rank operator, in particular the \(d_k\), so \(D\subseteq I_{\mathcal A}\). For \(\gamma\notin\mathcal A\), \eqref{eq:separated} gives
\[
 I_{\mathcal A}\subseteq I_{\Gamma\setminus\{\gamma\}},
 \qquad x_\gamma\notin I_{\Gamma\setminus\{\gamma\}} .
\]
For \(\gamma\in\mathcal A\), \(x_\gamma\) is a generator of \(I_{\mathcal A}\). This proves \eqref{eq:membership}.

To prove \eqref{eq:upper}, take distinct indices \(\alpha_1,\ldots,\alpha_s\in\Gamma\), and put \(H=\bigcup_{i<j}(\alpha_i\cap\alpha_j)\) and \(b_k=\sum_{i:k\in\alpha_i}a_i\). The set \(H\) is finite. In the identity
\[
 \sum_{i=1}^s a_i x_{\alpha_i}-\sum_{k\in H}b_kd_k=U M_b V ,
\]
the multiplier \(M_b\) equals \(b_k\) on block \(k\notin H\) and vanishes on the remaining coordinates. Each \(k\notin H\) belongs to at most one of the chosen sets. By unconditionality, \(\|M_b\|\le K\max_i|a_i|\), where \(K\) depends only on the basis. Since \(\sum_{k\in H}b_kd_k\in D\),
\[
 \dist\Big(\sum_{i=1}^s a_i x_{\alpha_i},D\Big)
 \le \|UM_bV\|\le K\|U\|\|V\|\max_i|a_i|.
\]

Partition \(\Gamma\) into \(\cc\) pairs and form all subfamilies containing exactly one member of each pair. The \(2^\cc\) resulting ideals are pairwise incomparable by \eqref{eq:membership}, and each is nonzero and proper. By Proposition~\ref{count}, at most \(\cc\) of these ideals belong to any one isomorphism class. If \(\lambda\) types occur, then \(2^\cc\leq\lambda\cdot\cc\), so \(\lambda=2^\cc\). One ideal of each type gives the required antichain.
\end{proof}

In the reflexive case we will first construct the block operators on a complemented subspace. We explain how to transfer their separation to the ambient space.

\begin{rem}\label{rem:compression}
The separation condition \eqref{eq:separated} passes to a separable space \(Y\) containing a complemented copy of \(X\). Choose bounded maps \(j:X\to Y\) and \(q:Y\to X\) with \(qj=\Id_X\). If the operators \(x_\alpha=UP_\alpha V\) satisfy \eqref{eq:separated} on \(X\), put \(y_\alpha=jx_\alpha q=(jU)P_\alpha(Vq)\). For any finite sum of two-sided multiples in \(\B(Y)\),
\[
 q\Big(\sum_i L_i y_{\beta_i}R_i\Big)j
       =\sum_i(qL_i j)x_{\beta_i}(qR_i j).
\]
For fixed \(\alpha\), let \(I_\alpha^X\) and \(I_\alpha^Y\) be the closed ideals generated by \(\{x_\beta:\beta\in\Gamma\setminus\{\alpha\}\}\) and \(\{y_\beta:\beta\in\Gamma\setminus\{\alpha\}\}\), respectively. The above identity gives \(qI_\alpha^Yj\subseteq I_\alpha^X\). Since \(qy_\alpha j=x_\alpha\), taking infima gives
\[
 0<\dist(x_\alpha,I_\alpha^X)
 \le \|q\|\,\|j\|\,\dist(y_\alpha,I_\alpha^Y).
\]
The lifted generators keep the common block form \((jU)P_\alpha(Vq)\). Corollary~\ref{blockcriterion} can thus be applied in \(\B(Y)\). In particular, it gives antichains of pairwise nonisomorphic ideals for the separated generators of Johnson and Schechtman in the
separable ambient spaces of \cite[Proposition~2.1, Corollary~2.3 and Remark~2.4(3)]{JS}.
\end{rem}

\subsection{The reflexive case and Rosenthal's spaces}\label{sec:refl}

Fix \(1<p<\infty\) with \(p\ne2\). For \(p>2\), Rosenthal \cite{R} realized a space \(Z_p\) as the closed span of independent random variables in \(L_p\). In the model of
Johnson and Schechtman \cite[Section~3]{JS}, it is the closed span of the vectors \(e_j+w_j f_j\) in \(\ell_p\oplus_\infty\ell_2\), where \(e_j\) and \(f_j\) are the \(j\)th unit vectors of \(\ell_p\) and \(\ell_2\), respectively, and the weights \(0<w_j\leq1\) satisfy \(\sum_{j:w_j<\varepsilon} w_j^{2p/(p-2)}=\infty\) for every
\(\varepsilon>0\). All weights satisfying this condition yield
isomorphic spaces \cite{JS}. For \(1<p<2\), \(Z_p\) denotes the dual of the model at the conjugate exponent \(p/(p-1)\). We use the complemented realization \(Z_p\hookrightarrow X_p\) from Rosenthal's construction, as recalled in \cite[Section~3]{JS}. For \(p<2\), this follows by taking adjoints at \(p'=p/(p-1)\): if \(qj=\Id_{Z_{p'}}\), then \(j^*q^*=\Id_{Z_{p'}^*}\). For \(1<p<2\), we use Remark~\ref{rem:compression} to transfer two block families from \(Z_p\) to \(X_p\).

\begin{lem}\label{lem:reflexive-blocks}
For \(1<p<2\), there are two almost disjoint block families on \(X_p\) satisfying the hypotheses of Corollary~\ref{blockcriterion}, over either scalar field. In one family, all generators are strictly singular. In the other, each generator is bounded below on a copy of \(\ell_2\).
\end{lem}
\begin{proof}
We divide the proof into three steps.

\noindent {\bf Step 1.} We construct the two families over the reals. Use \(q=p\) in the notation of Johnson and
Schechtman \cite{JS}. Their Proposition~3.2 constructs the operator on the Rosenthal model to which their block-separation criterion, Proposition~2.1, applies \cite{JS}. Together these give a model \(Z\) of \(Z_p\) with an unconditional basis, disjoint finite coordinate blocks, an operator \(T\in\B(Z)\), and an almost disjoint family \(\Gamma\) of \(\cc\) infinite subsets of \(\N\) such that the operators \(T_\alpha=TP_\alpha\) satisfy
\[
 T_\alpha\notin \ideal{\{T_\beta:\beta\in\Gamma\setminus\{\alpha\}\}}
 \quad\hbox{in }\B(Z).
\]
Each \(T_\alpha\) is bounded below on a copy of \(\ell_2\)
\cite[Remark~4.2]{JS}. For the small ideals, Johnson and Schechtman \cite[Remarks~4.3--4.4]{JS} fix a single right factor \(V_0\in\B(Z)\), denoted by \(UP\) in their paper. Here \(P\) projects onto a fixed complemented copy of the \(\ell_p\)-sum of their finite-dimensional block spaces, and \(U\) maps each block identically into \(Z\). In particular, neither factor depends on \(\alpha\). The estimates in \cite[Remark~4.3]{JS} show that each \(T_\alpha V_0\) is strictly
singular and lies outside the closed ideal generated by all \(T_\beta\) with \(\beta\ne\alpha\), hence also outside the ideal generated by the corresponding \(T_\beta V_0\).

\noindent{\bf Step 2.} We extend the two families to complex scalars. Put \(s_\alpha=T_\alpha W\) for \(W\in\{\Id_Z,V_0\}\). On the complexification \(Z^{\mathbb C}=Z+iZ\) take the norm
\[
 \|u+iv\|=\sup_{\theta\in[0,2\pi]}
                \|u\cos\theta-v\sin\theta\|_Z .
\]
It extends the real norm, makes conjugation isometric and satisfies \(\max\{\|u\|,\|v\|\}\le\|u+iv\|\le\|u\|+\|v\|\). A real operator \(S\) extends by \(S^{\mathbb C}(u+iv)=Su+iSv\);
the complexification norm preserves its operator norm. Real partial sums hence converge on both components of each complex vector. A complex diagonal multiplier splits into two real diagonal multipliers, so the complexified basis is again unconditional. For arbitrary bounded complex-linear operators \(A,B\) on the complexified space, write
\(A=A_1^{\mathbb C}+iA_2^{\mathbb C}\) and \(B=B_1^{\mathbb C}+iB_2^{\mathbb C}\), by restricting them to \(Z\) and taking real and imaginary parts. On real inputs, we have
\[
 \operatorname{Re}(A s_\beta^{\mathbb C}B)
       =A_1s_\beta B_1-A_2s_\beta B_2 .
\]
For any finite sum \(V\) of such multiples with \(\beta\ne\alpha\), its real part on \(Z\) belongs to the corresponding real ideal, and \(\|s_\alpha-\operatorname{Re}(V|_Z)\|\le
\|s_\alpha^{\mathbb C}-V\|\). Thus the two families are separated on the model over either field.

Under the real-linear identification \(u+iv\mapsto(u,v)\),
\(S^{\mathbb C}\) acts as \(S\oplus S\) with equivalent norms. Write \(\iota_k\) and \(\pi_k\) for the coordinate injections and projections of the real direct sum. If \(S\) is strictly singular, then \(S\oplus S=\iota_1S\pi_1+\iota_2S\pi_2\) is strictly singular because the strictly singular operators form a norm-closed operator ideal (see \cite[Chapter~1]{P}). This gives complex strict singularity since every infinite-dimensional complex subspace has infinite real dimension. Conversely, if \(S\) is bounded below by \(c>0\) on an infinite-dimensional real subspace \(E\), then for \(u,v\in E\),
\[
 \|S^{\mathbb C}(u+iv)\|
 \ge \max\{\|Su\|,\|Sv\|\}\ge \tfrac c2\|u+iv\|.
\]
Thus \(S\) is strictly singular exactly when \(S^{\mathbb C}\) is. If \(E\) is a real copy of \(\ell_2\), complexifying an isomorphism and its inverse identifies \(E+iE\) with complex \(\ell_2\) up to equivalent norms.

\noindent{\bf Step 3.} We transfer the families to \(X_p\).
Choose a complemented embedding \(j:Z\to X_p\) and a left inverse \(q:X_p\to Z\) in the real model. On complex \(L_p\), the usual norm satisfies the same bounds by the two component norms as above. Thus \(j^{\mathbb C}\) and \(q^{\mathbb C}\) are bounded for the usual \(L_p\)-norm, and they satisfy \(q^{\mathbb C}j^{\mathbb C}=\Id_{Z^{\mathbb C}}\) on the complexified model in complex \(L_p\). Write \(j,q,Z\) for the resulting objects over the chosen field. The operators \(x_\alpha=j s_\alpha q=(jT)P_\alpha(Wq)\) are separated by Remark~\ref{rem:compression}. For \(W=V_0\), they are strictly singular by the ideal property. For \(W=\Id_Z\), they are bounded below on the images under \(j\) of the corresponding copies of \(\ell_2\).
\end{proof}

We record the scalar-field detail for the duality argument used twice below. On a full real \(L_r[0,1]\), \(1<r<\infty\), strict singularity of \(T\) is equivalent to strict singularity of its adjoint. Milman proved one implication \cite{MilmanDual}, and Weis proved the equivalence \cite[Corollary~2]{Weis}; see also \cite[Theorem~2.4]{HST}. To pass to complex scalars, let \(C\) denote pointwise conjugation and write a complex-linear operator as \(T=A^{\mathbb C}+iB^{\mathbb C}\), where \(A,B\) are the real and imaginary parts on real inputs. Then
\[
 A^{\mathbb C}=(T+CTC)/2,\qquad B^{\mathbb C}=(T-CTC)/(2i).
\]
Conjugation carries complex subspaces onto complex subspaces of the same dimension and preserves norms. Hence, \(T\) is strictly singular if and only if \(CTC\) is. The ideal property and the complexification argument above now show that \(T\) is strictly singular exactly when both \(A\) and \(B\) are strictly singular. Under the bilinear pairing
\((f,g)\mapsto\int fg\), the adjoint is \(T^*=(A^*)^{\mathbb C}+i(B^*)^{\mathbb C}\). Applying real duality to \(A,B\) proves the same equivalence for \(T,T^*\) on the complex spaces.

Applying the counting criterion on \(Z_p\) itself gives antichains on Rosenthal's spaces as well.

\begin{cor}\label{cor:rosenthal}
For \(1<p<\infty\) with \(p\ne2\), there is an antichain of \(2^\cc\) nonzero small closed ideals in \(\B(Z_p)\) that are pairwise nonisomorphic as Banach spaces. There is also such an antichain of large proper closed ideals.
\end{cor}
\begin{proof}
For \(1<p<2\), the proof of Lemma~\ref{lem:reflexive-blocks} gives separation of the two families \(T P_\alpha W\) on \(Z\) before the embedding into \(X_p\). Corollary~\ref{blockcriterion} gives the large antichain for \(W=\Id_Z\) and the small one for \(W=V_0\). An isomorphism \(H:Z\to Z_p\) transfers them by \(S\mapsto HSH^{-1}\). In the complex case, the dual model agrees, up to equivalent norms, with the complexification of the real dual: a complex functional is determined by the real and imaginary parts of its restriction to the real model, and each such pair extends by complex linearity.

For \(2<p<\infty\), set \(r=p/(p-1)\). By reflexivity and the dual model \(Z_p\cong Z_r^*\), the adjoint map, followed by conjugation by this isomorphism, gives a correspondence between ideals that preserves both inclusion and Banach-space isomorphism type. To check that it preserves small and large ideals, choose \(j:Z_r\to X_r\) and \(q:X_r\to Z_r\) with \(qj=\Id\). Write \(\mathcal S(E)\) for the strictly singular operators on \(E\). For \(S\in\B(Z_r)\),
\[
\begin{aligned}
 S\in\mathcal S(Z_r)
 &\iff jSq\in\mathcal S(X_r)\\
 &\iff q^*S^*j^*\in\mathcal S(X_r^*)\\
 &\iff S^*\in\mathcal S(Z_r^*).
\end{aligned}
\]
The middle equivalence uses the Milman--Weis theorem on \(X_r\) in the scalar field under consideration. Here \(jSq\) acts on the full Lebesgue space and its adjoint is
\(q^*S^*j^*\). The first and last follow from the ideal property, since \(S=q(jSq)j\) and \(S^*=j^*(q^*S^*j^*)q^*\). This transfers both antichains from \(r\) to \(p\).
\end{proof}

\subsection{The Walsh construction on \texorpdfstring{$L_1[0,1]$}{L1[0,1]}}\label{sec:walsh}

Johnson, Pisier and Schechtman \cite[proof of Theorem~3.1]{JPS} used maps sending the unit vectors of \(\ell_1\) to characters on finite sign groups. Their separation argument counts how many target characters one source character can approximate after an operator is
applied. We use this counting idea on a missing level of an arbitrary finite sum of two-sided multiples. To apply Corollary~\ref{blockcriterion} on \(X=X_1\), we construct a single sequence of Walsh blocks and vary the set of retained levels. This allows us to compare a generator
with an entire ideal by looking for levels outside finite unions of the competing index sets. Corollary~\ref{distance} gives the precise distance. The \(k\)th block has \(N_k\) characters on \(m_k\) atoms, with \(\log(2m_k)/N_k\to0\). Every set of at most \(N_k\) distinct characters from later blocks is independent. Lemma~\ref{compression} therefore bounds the contribution of those blocks to an approximation on the \(k\)th block.

We equip the \(m\)-point space underlying \(L_1^m\) with the uniform probability measure. A Rademacher variable takes the values \(\pm1\) with equal probability. We write \(\log\) for the natural logarithm.
\begin{lem}\label{compression}
Let \((\Omega,\mu)\) be a probability space and let \(C:L_1(\Omega,\mu)\to L_1^m\) be a bounded linear operator. There is a nonnegative function \(g_C\in L_1^m\) such that \(\|g_C\|_1\leq\|C\|\) and \(|Cw|\leq g_C\) whenever \(|w|\leq1\). If \(w_1,\ldots,w_s\) are independent Rademacher variables, then
\begin{equation}\label{entropy}
 \sum_{i=1}^s\|Cw_i\|_1\leq 2\|C\|\sqrt{2s\log(2m)}.
\end{equation}
For the counting bound, let \(t\ge1\) be an integer and let \(\mathcal W\) be a family of Rademacher variables. Assume that every subfamily of at most \(t\) distinct variables is independent. For \(\tau>0\), put \(b=8\|C\|^2\tau^{-2}\log(2m)\). If \(b<t\), at most \(b\)
members \(w\in\mathcal W\) satisfy \(\|Cw\|_1>\tau\).
\end{lem}

\begin{proof}
Write \((Cf)(a)=\int h_af\,d\mu\), \(h_a\in L_\infty(\mu)\). For each \(u=(u_a)_{a=1}^m\) with \(\|u\|_\infty\le1\), duality gives \(\|m^{-1}\sum_a u_a h_a\|_\infty\le\|C\|\). For \(u\) in a countable dense subset of the unit ball of \(\ell_\infty^m\),
these bounds hold off a common null set. Taking the supremum over \(u\) gives
\[
 m^{-1}\sum_a|h_a|\le\|C\|\ \text{a.e.},\qquad
 g_C(a)=\int |h_a|\,d\mu,\qquad
 \|g_C\|_1\le\|C\|.
\]
Integrating \(|h_aw|\le |h_a|\) gives \(|Cw|\le g_C\) whenever \(|w|\le1\).

Choose scalars \(c_{ia}\) with \(|c_{ia}|\leq1\) such that \(c_{ia}(Cw_i)(a)=|(Cw_i)(a)|\). Summing the coordinate formulas and applying the bound on \(m^{-1}\sum_a |h_a|\), we obtain
\begin{align*}
 \sum_i\|Cw_i\|_1
  &=\left|\int_\Omega m^{-1}\sum_a h_a\sum_i c_{ia}w_i\,d\mu\right|\\
 &\leq\int_\Omega\left(m^{-1}\sum_a |h_a|\right)
              \max_{a\leq m}\left|\sum_i c_{ia}w_i\right|\,d\mu\\
 &\leq\|C\|\,\E\max_{a\leq m}\left|\sum_i c_{ia}w_i\right|.
\end{align*}
For real \(c_{ia}\) with \(|c_{ia}|\le1\), put \(Z_a=\sum_i c_{ia}w_i\).
Independence and Jensen's inequality give, for \(\lambda>0\),
\begin{align*}
 \E e^{\pm\lambda Z_a}
   &=\prod_i\cosh(\lambda c_{ia})\le e^{s\lambda^2/2},\\
 e^{\lambda\E\max_a|Z_a|}
   &\le\E e^{\lambda\max_a|Z_a|}
    \le\sum_{a=1}^m\E\big(e^{\lambda Z_a}+e^{-\lambda Z_a}\big)
    \le 2m e^{s\lambda^2/2}.
\end{align*}
Minimizing \(\lambda^{-1}\log(2m)+s\lambda/2\) gives
\(\E\max_a|Z_a|\le\sqrt{2s\log(2m)}\). For complex coefficients, use \(\max_a|Z_a|\le\max_a|\operatorname{Re}Z_a|+\max_a|\operatorname{Im}Z_a|\) to obtain \eqref{entropy}.

If more than \(b\) members \(w\) of \(\mathcal W\) satisfy
\(\|Cw\|_1>\tau\), choose \(s=\lfloor b\rfloor+1\le t\) of them. By independence and \eqref{entropy},
\[
 s\tau<2\|C\|\sqrt{2s\log(2m)}
 \quad\Longrightarrow\quad s<8\|C\|^2\tau^{-2}\log(2m)=b,
\]
which leads to a contradiction.
\end{proof}

Put \(N_0=2\). Given \(N_{k-1}\), choose an integer \(N_k>N_{k-1}\) so large that, with \(d_k=N_{k-1}\lceil\log_2(2N_k)\rceil\),
\begin{equation}\label{scales}
 \frac{1+d_k+\sum_{1\leq r<k}N_r}{N_k}\leq2^{-k}.
\end{equation}
Once \(N_1,\ldots,N_{k-1}\) are fixed, the numerator in \eqref{scales} grows at most logarithmically in \(N_k\). Let \(\F\) denote the field with two elements and put \(G_k=\F^{d_k}\), \(m_k=|G_k|=2^{d_k}\), and equip \(\Omega=\prod_{k\ge1}G_k\) with the product \(\mu\) of the uniform probability measures. Grouping the binary digits on \([0,1]\) into successive blocks of lengths \(d_k\) identifies \(L_1(\Omega)\) isometrically with \(X\).

We now choose the characters on the groups \(G_k\) so that the counting estimate in Lemma~\ref{compression} applies to the later levels.

\begin{lem}\label{blocks}
There exists an orthonormal family of characters in \(L_2(\Omega)\) of the form \(v_{k,i}(\omega)=(-1)^{\langle a_{k,i},\omega_k\rangle}\), where \(k\ge1\), \(1\le i\le N_k\), and \(a_{k,i}\in G_k\). For every \(k\), any subfamily of at most \(N_k\) distinct characters from levels \(r>k\) consists of independent Rademacher variables.
\end{lem}
\begin{proof}
Fix a level \(r\) and put \(t=N_{r-1}\). At each step exclude the sums of at most \(t-1\) previously chosen vectors, including the empty sum. The number of excluded vectors is at most
\[
 \sum_{j=0}^{t-1}\binom{N_r}{j}<(2N_r)^t\le 2^{d_r}=|G_r|.
\]
Thus we can choose \(N_r\) vectors such that every subfamily of at most \(t\) vectors is linearly independent over \(\F\). Distinct characters within each block are orthogonal. Characters from different blocks are centered and depend on independent coordinates, so they too are orthogonal. For \(r>k\) and \(s\le N_k\le N_{r-1}\), any \(s\) distinct chosen vectors define a surjection \(G_r\to\F^s\), \(x\mapsto(\langle a_j,x\rangle)_{j=1}^s\). Its uniform output gives independent signs within the level. The product measure gives independence across levels.
\end{proof}

Let \(\Sigma=\{(k,i):k\geq1,\ 1\leq i\leq N_k\}\). Partition \(\Omega\), up to a null set, into countably many sets \(H_s\) of positive measure indexed by \(s\in\Sigma\). Define contractions
\[
 Q:X\to\ell_1(\Sigma),\quad (Qf)_s=\int_{H_s} f\,d\mu,
 \qquad j:\ell_1(\Sigma)\to X,\quad je_s=\mu(H_s)^{-1}\ind_{H_s}.
\]
Then \(Qj=\Id_{\ell_1(\Sigma)}\). Define \(J:\ell_1(\Sigma)\to X\) by \(Je_{k,i}=v_{k,i}\). For \(A\subseteq\N\), let \(D_A\) be the diagonal coordinate projection onto levels in \(A\), and put
\begin{equation}\label{generators}
                 T_A=JD_AQ.
\end{equation}
Indeed \(\|Ja\|_1\le\sum_s|a_s|\|v_s\|_1=\|a\|_1\), so each \(T_A\) is a contraction. If \(k\in A\), then \(T_Aje_{k,i}=v_{k,i}\), so \(\|T_A\|=1\) for \(A\ne\varnothing\). If \(A\) is finite, \(T_A\) has finite rank.

The Walsh operators on \(X_1\) factor through \(\ell_1\hookrightarrow\ell_2\). The coefficient operators on \(C[0,1]\) and on \(\ell_\infty\) will factor through \(\ell_2\hookrightarrow c_0\). The needed estimates follow from Milman's flat-vector lemma \cite{MilmanFlat}, which says that an \(n\)-dimensional subspace of \(c_0\) contains a unit vector attaining its supremum norm in at least \(n\) coordinates. We include its short extreme-point proof, which works over either scalar field.

\begin{lem}\label{lem:inclusions}
Let \(I\) be a countable index set and let \(n\) be a positive integer. Every \(n\)-dimensional subspace of \(\ell_1(I)\) contains a nonzero vector \(z\) with \(\|z\|_2\leq n^{-1/2}\|z\|_1\), and every \(n\)-dimensional subspace of \(\ell_2(I)\) contains a nonzero vector \(z\) with \(\|z\|_\infty\leq n^{-1/2}\|z\|_2\).
\end{lem}
\begin{proof}
Let \(F\) be an \(n\)-dimensional subspace of \(c_0(I)\), with the supremum norm. Regarded as a convex set over the reals, its unit ball is compact in finite dimension, so it has an extreme point \(z\), necessarily of norm one. Set \(J=\{i:|z_i|=1\}\). If \(|J|<n\), the coordinate map \(F\to\mathbb K^J\) has a nonzero kernel, where \(\mathbb K\) denotes the scalar field. Choose \(u\) in this kernel with \(\|u\|_\infty=1\). Since \(z\in c_0(I)\),
\[
 b=\sup_{i\notin J}|z_i|<1,\qquad
 \|z\pm\tfrac{1-b}{2}u\|_\infty\le1 ,
\]
contradicting extremality. Hence, \(|J|\ge n\) and \(\|z\|_\infty=1\). For \(F\subset\ell_2(I)\), this gives \(\|z\|_2^2\ge|J|\ge n\). For \(F\subset\ell_1(I)\), we also have \(\sqrt n\,\|z\|_2\le\|z\|_2^2\le\|z\|_\infty\|z\|_1=\|z\|_1\).
\end{proof}

We need finite strict singularity for every member of the closed ideal generated by the Walsh operators. The estimates for the two inclusions give this whenever the generators factor through the same inclusion.

\begin{cor}\label{cor:fss-factor}
Fix one of the two natural inclusions \(\ell_1\hookrightarrow\ell_2\) or \(\ell_2\hookrightarrow c_0\). If every member of a family in \(\B(Y)\) factors through that inclusion on a countable index set, then its closed ideal consists of finitely strictly singular operators.
\end{cor}
\begin{proof}
Let \(u_I\) denote the chosen inclusion on \(I\). Each finite sum of two-sided multiples of the given operators has the form \(S=\sum_{\ell=1}^h B_\ell u_{I_\ell}A_\ell\). Taking the disjoint union \(I=\bigsqcup_{\ell=1}^h I_\ell\) yields bounded maps \(A:x\mapsto(A_\ell x)_\ell\) and \(B:(z_\ell)_\ell\mapsto\sum_\ell B_\ell z_\ell\) with \(S=Bu_I A\). Fix \(E\subset Y\) with \(\dim E=n\). If \(E\cap\ker A\ne\{0\}\), then \(S\) vanishes on a unit vector in \(E\). Otherwise Lemma~\ref{lem:inclusions}, applied to \(A(E)\), gives a unit vector \(x\in E\) such that
\[
 \|Sx\|\le\|B\|\,\|u_I Ax\|
 \le n^{-1/2}\|B\|\,\|Ax\|
 \le n^{-1/2}\|B\|\,\|A\|.
\]
Given \(T\) in the norm closure and \(\epsilon>0\), choose \(S\) with \(\|T-S\|<\epsilon/2\), then \(n\) with \(n^{-1/2}\|B\|\|A\|<\epsilon/2\). For every such \(E\), the chosen unit vector satisfies \(\|Tx\|\le\|T-S\|+\|Sx\|<\epsilon\).
\end{proof}

For the operators in \eqref{generators}, orthonormality gives \(J=V i_\Sigma\), where \(i_\Sigma:\ell_1(\Sigma)\hookrightarrow\ell_2(\Sigma)\) and \(V:\ell_2(\Sigma)\to X\) is synthesis against the \(v_s\). The series \(Vz=\sum_s z_s v_s\) converges in \(L_2(\Omega)\) with \(\|Vz\|_2=\|z\|_2\), and hence in \(X=L_1(\Omega)\), since \(\mu(\Omega)=1\). Thus \(T_A=V i_\Sigma D_AQ\) satisfies Corollary~\ref{cor:fss-factor}.

The separation estimate rests on two bounds for the same covering problem. On a level omitted by the approximant, each of the \(N_k\) target characters requires a source character with a large coefficient. A fixed source character for a fixed left multiplier can account for only a bounded number of targets. Earlier levels contain \(o(N_k)\) characters altogether. On later levels, the counting estimate in Lemma~\ref{compression} needs independence only for subfamilies of size at most \(N_k\).

\begin{prop}\label{separation}
Let \(A,B_1,\ldots,B_h\) be subsets of \(\N\) such that
\(A\setminus\bigcup_{\ell=1}^h B_\ell\) is infinite.
For every choice of operators \(L_\ell,R_\ell\in\B(X)\), \(1\le\ell\le h\),
\[
 \left\|T_A-\sum_{\ell=1}^h L_\ell T_{B_\ell}R_\ell\right\|\geq1.
\]
\end{prop}
\begin{proof}
Let \(S=\sum_{\ell=1}^h L_\ell T_{B_\ell}R_\ell\) and set \(e=\|T_A-S\|\). Assume that \(e<1\). Put
\[
 \eta=(1-e)/3,\qquad M=(1+\textstyle\sum_\ell\|L_\ell\|)/\eta,\qquad
 C_R=1+\textstyle\sum_\ell\|R_\ell\|,\qquad \tau=\eta/C_R.
\]
We will count the pairs \((\ell,w)\) witnessing a coefficient larger than \(\tau\) for at least one target character on level \(k\). If \(\mathcal P_k\) denotes this set, the two bounds to be proved are
\begin{equation}\label{eq:walsh-witness-counts}
 \frac{\tau^2}{M^2}N_k\ \le\ |\mathcal P_k|\ \le\
 h\sum_{r<k}N_r+
 8\tau^{-2}\log(2m_k)\sum_{\ell=1}^h\|L_\ell\|^2
\end{equation}
for every sufficiently large omitted level \(k\in A\setminus\bigcup_\ell B_\ell\). All constants in these bounds are fixed before \(k\) is chosen. The proof will be divided into three steps.

\noindent{\bf Step 1.} We find a witness for each target character. For each \(k\in A\setminus\bigcup_\ell B_\ell\), let \(P_k:X\to L_1(G_k)\) be integration over the other coordinates, and set \(C_\ell=P_kL_\ell\). For the functions \(g_{C_\ell}\) of Lemma~\ref{compression}, put
\[
 E_k=\Big\{a:\sum_\ell g_{C_\ell}(a)\le M\Big\},\qquad
 \mu_k(G_k\setminus E_k)
 \le M^{-1}\sum_\ell\|g_{C_\ell}\|_1\le\eta .
\]
Here \(\mu_k\) is the uniform probability measure on \(G_k\). On \(E_k\), the pointwise bound \(|C_\ell w|\le g_{C_\ell}\) from Lemma~\ref{compression} gives \(\|\ind_{E_k}C_\ell w\|_\infty\le M\) whenever \(|w|\le1\).

For \(1\le i\le N_k\), write \(v_i\) for \(v_{k,i}\) on \(G_k\) and
set \(y_i=je_{k,i}\). Since \(P_kT_Ay_i=v_i\) and \(\|y_i\|_1=1\), \(\|P_k S y_i-v_i\|_1\le e\). Using \(|v_i|=1\) and the reverse triangle inequality gives
\begin{equation}\label{trace}
 \left|\int_{E_k}\overline{v_i}\,P_k S y_i\,d\mu_k\right|
 \ge \mu_k(E_k)-\|P_k S y_i-v_i\|_1
 \ge 1-\eta-e=2\eta .
\end{equation}
Write \(a_{\ell,w}^{(i)}\) for the coordinates of \(D_{B_\ell}QR_\ell y_i\), indexed by the characters from the levels in \(B_\ell\). Then
\[
 P_k S y_i=\sum_{\ell,w}a_{\ell,w}^{(i)}C_\ell w,\qquad
 \sum_{\ell,w}|a_{\ell,w}^{(i)}|\le\sum_\ell\|R_\ell\|<C_R .
\]
By absolute convergence and \eqref{trace}, for each \(i\),
\[
 2\eta\le C_R\sup_{\ell,w}
 \left|\int_{E_k}\overline{v_i}\,C_\ell w\,d\mu_k\right| .
\]
Since \(C_R\tau=\eta\), some pair \((\ell,w)\) satisfies
\begin{equation}\label{witness}
 \tau<\left|\int_{E_k}\overline{v_i}\,C_\ell w\,d\mu_k\right|
 \le\|C_\ell w\|_1 .
\end{equation}

\noindent{\bf Step 2.} We bound the number of witnesses from below. For \(1\le\ell\le h\) and each character \(w\) from a level in \(B_\ell\), let \(J_{\ell,w}\) be the set of indices \(1\le i\le N_k\) for which \eqref{witness} holds, and put \(\mathcal P_k=\{(\ell,w):J_{\ell,w}\ne\varnothing\}\). Bessel's inequality gives
\[
 \tau^2 |J_{\ell,w}|
 \le \sum_{i=1}^{N_k}\left|\int_{E_k}\overline{v_i}\,C_\ell w\,d\mu_k\right|^2
 \le \|\ind_{E_k}C_\ell w\|_2^2\le M^2 .
\]
Since the \(J_{\ell,w}\) cover \(\{1,\ldots,N_k\}\),
\[
 N_k\le\sum_{(\ell,w)\in\mathcal P_k}|J_{\ell,w}|
 \le |\mathcal P_k|\, M^2/\tau^2 .
\]
This proves the lower bound in \eqref{eq:walsh-witness-counts}.

\noindent{\bf Step 3.} We derive the conflicting upper bound. There are at most \(h\sum_{r<k}N_r\) pairs below level \(k\) and none at level \(k\). For each \(\ell\), put
\(b_{\ell,k}=8\|L_\ell\|^2\tau^{-2}\log(2m_k)\). Since \(m_k=2^{d_k}\), \eqref{scales} gives \(\log(2m_k)/N_k\le 2^{-k}\log 2\). Thus \(b_{\ell,k}<N_k\) for all \(\ell\) once \(k\) is large. Later characters are independent in sets of size at most \(N_k\) by Lemma~\ref{blocks}. Since \(\|C_\ell\|\le\|L_\ell\|\), Lemma~\ref{compression} with \(t=N_k\) shows that at most \(b_{\ell,k}\) of them satisfy \(\|C_\ell w\|_1>\tau\). This proves the upper bound in \eqref{eq:walsh-witness-counts}. Divide that inequality by \(N_k\). By \eqref{scales}, its upper bound tends to zero along the infinitely many omitted levels, while its lower
bound is the fixed positive number \(\tau^2/M^2\).
\end{proof}

\Needspace{5\baselineskip}
The converse to Proposition~\ref{separation} follows by factoring the covered levels of \(A\) through the corresponding generators.

\begin{cor}\label{distance}
Let \(\mathcal F\) be a nonempty family of infinite subsets of \(\N\), and let \(I(\mathcal F)\) be the norm-closed two-sided ideal generated by the \(T_B\) with \(B\in\mathcal F\). Write \(A\subseteq^* U\) when \(A\setminus U\) is finite. For every \(A\subseteq\N\),
\[
 \dist(T_A,I(\mathcal F))=
 \begin{cases}
 0 &\text{if \(A\subseteq^* B_1\cup\cdots\cup B_h\) for some \(B_1,\ldots,B_h\in\mathcal F\)},\\
 1 &\text{otherwise.}
 \end{cases}
\]
\end{cor}
\begin{proof}
Suppose first that some \(B_1,\ldots,B_h\in\mathcal F\) leave a finite remainder \(F=A\setminus\bigcup_{\ell=1}^h B_\ell\), and set \(U_\ell=(A\cap B_\ell)\setminus\bigcup_{i<\ell} B_i\). Using \(Qj=\Id_{\ell_1(\Sigma)}\) in \eqref{generators}, and noting that \(D_{B_\ell}D_{U_\ell}=D_{U_\ell}\), we obtain
\[
 T_{U_\ell}=T_{B_\ell}\,jD_{U_\ell}Q,\qquad
 T_A=T_F+\sum_{\ell=1}^h T_{U_\ell}.
\]
The ideal \(I(\mathcal F)\) contains a nonzero \(T_B\), hence every finite-rank operator. In particular \(T_F\in I(\mathcal F)\), which gives \(T_A\in I(\mathcal F)\). Otherwise Proposition~\ref{separation} gives \(\|T_A-S\|\ge1\) on the dense subspace of finite sums of two-sided multiples. Hence
\[
 1\le\inf_{S\in I(\mathcal F)}\|T_A-S\|
   =\dist(T_A,I(\mathcal F))\le\|T_A\|\le1 .
\]
This completes the proof.
\end{proof}

Now we can come to the proof of Theorem~\ref{main}.

\begin{proof}[Proof of Theorem~\ref{main}]
	The proof is divided into three steps.
	
\noindent{\bf Step 1.} For \(1<p<2\), we apply Corollary~\ref{blockcriterion} separately to the two families of Lemma~\ref{lem:reflexive-blocks}. It yields \(2^\cc\) pairwise incomparable, pairwise nonisomorphic ideals in each case. The first family generates small ideals by the ideal property of strictly singular operators. Every nonzero ideal selected from the second family contains a generator bounded below on a copy of \(\ell_2\), and separation makes each selected ideal proper.

\noindent {\bf Step 2.} We pass to \(2<p<\infty\) by duality.
Let \(r=p/(p-1)\) and identify \(X_p=X_r^*\) using the bilinear pairing. Reflexivity makes the canonical isometry
\(J_r:X_r\to X_r^{**}\) onto. Given \(S\in\B(X_p)\), set
\(T=J_r^{-1}S^*J_r\). For \(x\in X_r\) and \(f\in X_p\),
\[
 (T^*f)(x)=f(Tx)=(S^*J_rx)(f)=(Sf)(x).
\]
Hence \(T^*=S\). The adjoint map is a surjective linear isometry that reverses products, so it takes each closed two-sided ideal isometrically onto a closed two-sided ideal and preserves inclusion in both directions. By the Milman--Weis equivalence in Section~\ref{sec:refl}, \(T\) is strictly singular on \(X_r\) if and only if \(T^*\) is strictly singular on \(X_p\). The images of the two antichains consequently consist of small and large ideals, respectively.

\noindent {\bf Step 3.} For \(p=1\), we identify the nodes of the infinite binary tree with \(\N\) and let \(\Gamma\) be its \(\cc\) branches. For distinct \(\alpha,\beta\in\Gamma\),
\(|\alpha\cap\beta|<\infty\). Thus \(\alpha\setminus\bigcup_{\beta\in F}\beta\) is infinite for every finite \(F\subseteq\Gamma\setminus\{\alpha\}\). Corollary~\ref{distance} gives
\[
 \dist\left(T_\alpha,\ideal{\{T_\beta:\beta\in\Gamma,\ \beta\ne\alpha\}}\right)=1.
\]
This distance estimate verifies the separation condition \eqref{eq:separated} with \(Z=\ell_1(\Sigma)\),
\(U=J\), \(V=Q\), and the coordinate projections \(D_A\) in
\eqref{generators}. Corollary~\ref{blockcriterion} now gives
\(2^\cc\) pairwise incomparable and pairwise nonisomorphic ideals. By Corollary~\ref{cor:fss-factor}, every operator in these ideals is finitely strictly singular.

For each \(1\le p<\infty\) with \(p\ne2\), the corresponding antichain
thus represents \(2^\cc\) distinct Banach-space isomorphism types.
Since \(\B(X_p)\) has at most \(2^\cc\) closed ideals, this is the exact count.
\end{proof}

\Needspace{4\baselineskip}
For complemented embeddings, we apply Proposition~\ref{count} to each ambient space separately.

\begin{proof}[Proof of Corollary~\ref{cor:ambient-embedding}]
Fix one of the antichains constructed in the proof of Theorem~\ref{main} and a Banach space \(W\) with \(|W|\le\cc\). For \(1\le p<2\), the antichain is selected from the indexed ideals in the proof of Corollary~\ref{blockcriterion}. By Proposition~\ref{count}, at most \(\cc\) of these ideals are isomorphic to complemented subspaces of \(W\). For \(2<p<\infty\), the adjoint map used in the proof of Theorem~\ref{main} takes each ideal at the conjugate exponent isometrically onto its image. The same bound therefore holds for the image antichain.

Since \(|\B(X_p)|\le\cc\), we may include \(\B(X_p)\) among the spaces to be considered. Removing the exceptional ideals for every \(W\in\mathcal W\cup\{\B(X_p)\}\) removes at most \(\max\{\cc,|\mathcal W|\}<2^\cc\) ideals in all. The remaining \(2^\cc\) members form the required subfamily.
\end{proof}

\bigskip

\section{Counting closed ideals at the endpoints}\label{sec:endpoints}

\subsection{The Walsh ideals on \texorpdfstring{$L_1[0,1]$}{L1[0,1]}}
Write \(\ideal{T}\) for the closed principal ideal generated by \(T\). Index the Walsh operators of Subsection~\ref{sec:walsh} by the \(\cc\) branches \(\Gamma\) from the proof of Theorem~\ref{main}. For each \(\alpha\in\Gamma\), Corollary~\ref{distance} gives
\[
 \dist\bigl(T_\alpha,\ideal{\{T_\beta:\beta\in\Gamma,\ \beta\ne\alpha\}}\bigr)=1 .
\]
In particular, the \(\cc\) principal ideals \(\ideal{T_\alpha}\) are distinct. Taking subfamilies gives the total count in Theorem~\ref{th:endpoint-counts}.

\subsection{Transfer to \texorpdfstring{$C[0,1]$}{C[0,1]}}
In the proof of \cite[Corollary~3.2]{JPS}, Johnson, Pisier and Schechtman used character coefficients on the Cantor set and a complemented copy of \(c_0\) to obtain \(\cc\) small closed ideals. Here we use the Walsh family of Lemma~\ref{blocks} and construct a
contraction on operator spaces that transfers its distance-one separation to \(Y=C[0,1]\). Enumerating the binary coordinates identifies \(\Omega\) with the
Cantor set \(\Delta\subset[0,1]\). Regard the product probability measure \(\mu\) as a measure on \([0,1]\) supported on \(\Delta\) and put \(X=L_1(\Delta,\mu)\). We keep \(Q,j,J,D_A\) and \(T_A=JD_AQ\) from \eqref{generators}. We use the same level projection \(D_A\) on \(\ell_1(\Sigma)\), \(\ell_2(\Sigma)\) and \(c_0(\Sigma)\), so that \((D_A|_{c_0(\Sigma)})^*=D_A|_{\ell_1(\Sigma)}\).

For \(f\in Y\), define the coefficients
\[
                  (Wf)_s=\int_\Delta f v_s\,d\mu,\qquad s\in\Sigma.
\]
Bessel's inequality gives \(\|Wf\|_2\leq\|f\|_{L_2(\mu)} \leq\|f\|_\infty\). We view \(W\) as a contraction from \(Y\) into \(c_0(\Sigma)\), factoring through the inclusion \(u_\Sigma:\ell_2(\Sigma)\to c_0(\Sigma)\).

Choose pairwise disjoint open intervals in \((0,1)\) with right endpoints tending to zero and index them by an enumeration of \(\Sigma\). In the \(s\)th interval choose two points \(t_s^+,t_s^-\) and a real continuous function \(\psi_s\) supported there, with \(\|\psi_s\|_\infty=1\) and \(\psi_s(t_s^\pm)=\pm1\). Define
\[
 i:c_0(\Sigma)\to Y,\quad ie_s=\psi_s,\qquad
 r:Y\to c_0(\Sigma),\quad (rf)_s=\tfrac12\big(f(t_s^+)-f(t_s^-)\big).
\]
Disjoint supports make \(i\) isometric, and continuity at zero gives \(rf\in c_0(\Sigma)\). The defining formulas give \(ri=\Id_{c_0(\Sigma)}\) and \(\|r\|=1\). For \(A\subseteq\N\), put \(K_A=iD_AW\in\B(Y)\).

We compare the distances to the two ideals by recovering the Walsh operators \(T_A\) from the adjoints \(K_A^*\).

\begin{prop}\label{prop:continuousdistance}
Let \(\mathcal F\) be a nonempty family of infinite subsets of \(\N\). Denote by \(I_X(\mathcal F)\) and \(I_Y(\mathcal F)\) the closed ideals generated, respectively, by the operators \(T_B\) on \(X\) and \(K_B\)
on \(Y\), for \(B\in\mathcal F\). Then for every \(A\subseteq\N\),
\[
             \dist(K_A,I_Y(\mathcal F))
             =\dist(T_A,I_X(\mathcal F)).
\]
By Corollary~\ref{distance}, the common distance is zero precisely when a finite union of members of \(\mathcal F\) contains all but finitely many points of \(A\). In all other cases, it is one.
\end{prop}
\begin{proof}
By the Riesz representation theorem, \(Y^*=M[0,1]\) with
\(\nu(f)=\int f\,d\nu\). We use signed measures over \(\mathbb R\) and complex measures over \(\mathbb C\); the latter pairing is bilinear. The Walsh characters are real, so their coefficients have the same formula over both fields. For \(g\in X\) and \(\nu\in Y^*\), put
\[
 \iota g=g\mu,\qquad P\nu=\frac{d\nu_{\mathrm{ac}}}{d\mu},
 \qquad P\iota=\Id_X,\qquad \|\iota\|=\|P\|=1 ,
\]
Here \(\nu_{\mathrm{ac}}\) is the absolutely continuous part in the Lebesgue decomposition relative to \(\mu\). Its variation norm is \(\int |P\nu|\,d\mu\le\|\nu\|\), and \(\|\iota g\|=\|g\|_1\). For \(a\in\ell_1(\Sigma)\) and \(f\in Y\), absolute convergence gives
\[
  \langle W^*a,f\rangle=\sum_{s\in\Sigma}a_s\int_\Delta f v_s\,d\mu
  =\int_\Delta f(Ja)\,d\mu .
\]
Thus \(W^*=\iota J\) and \(K_B^*=\iota JD_B i^*\). Define the contraction
\[
       \Phi:\B(Y)\to\B(X),\qquad \Phi(H)=PH^*r^*Q .
\]
From \(P\iota=\Id_X\) and \(i^*r^*=\Id_{\ell_1(\Sigma)}\), we obtain \(\Phi(K_A)=T_A\). For \(L,R\in\B(Y)\), set \(U_R=PR^*\iota\) and \(V_L=ji^*L^*r^*Q\). Since \(Qj=\Id\),
\[
 \Phi(LK_BR)=(PR^*\iota)JD_B i^*L^*r^*Q=U_R T_B V_L .
\]
Passing to closed linear spans gives \(\Phi(I_Y(\mathcal F))\subseteq I_X(\mathcal F)\). Consequently,
\[
 \dist(T_A,I_X(\mathcal F))
 \le \inf_{H\in I_Y(\mathcal F)}\|\Phi(K_A-H)\|
 \le \dist(K_A,I_Y(\mathcal F))\le\|K_A\|\le1 .
\]
If \(\dist(T_A,I_X(\mathcal F))=1\), both distances are therefore one. For the zero-distance case, we construct an element of the target ideal explicitly. If \(\dist(T_A,I_X(\mathcal F))=0\), Corollary~\ref{distance} gives \(B_1,\ldots,B_h\in\mathcal F\) with finite remainder
\(F_0=A\setminus\bigcup_\ell B_\ell\). Set \(U_\ell=(A\cap B_\ell)\setminus\bigcup_{j<\ell}B_j\).
Since \(ri=\Id_{c_0(\Sigma)}\) and \(U_\ell\subseteq B_\ell\),
\[
 (iD_{U_\ell}r)K_{B_\ell}=iD_{U_\ell}D_{B_\ell}W=K_{U_\ell},
 \qquad K_A=K_{F_0}+\sum_{\ell=1}^h K_{U_\ell}.
\]
Since \(\Phi(K_{B_1})=T_{B_1}\ne0\), \(I_Y(\mathcal F)\) contains every finite-rank operator, including \(K_{F_0}\). Thus \(K_A\in I_Y(\mathcal F)\).
\end{proof}

Writing \(W_2:Y\to\ell_2(\Sigma)\) for the Walsh coefficient map, we have \(K_A=iD_A u_\Sigma W_2\), where \(u_\Sigma:\ell_2(\Sigma)\to c_0(\Sigma)\) is the natural inclusion. Corollary~\ref{cor:fss-factor} thus applies to the entire family \((K_A)\).

\subsection{The nonseparable space \texorpdfstring{$L_\infty[0,1]$}{L-infinity[0,1]}}\label{sec:nonseparable-count}

Put \(X=\ell_\infty=C(K)\), where \(K=\beta\omega\) is the Stone--\v{C}ech compactification of \(\omega\), and let \(\omega^*=K\setminus\omega\) be the set of free ultrafilters. Our aim is to find operators \(S_{\mathfrak u}\in\B(X)\), one for each \(\mathfrak u\in\omega^*\), each at distance one from the closed ideal generated by the others. Then the ideal generated by a subfamily contains exactly the generators indexed by that subfamily. Since \(|\omega^*|=2^\cc\), this gives \(2^{2^\cc}\) closed ideals. Corollary~\ref{inf:lebesgue-transfer} carries the separation to \(L_\infty[0,1]\). The adjoints of the operators in the small ideals on \(X_1\) from Theorem~\ref{main}\eqref{part:e} generate \(2^\cc\) distinct closed ideals on \(X_\infty\) \cite[Corollary~4.4]{JPS}.

Identify \(\omega\) with the binary tree \(V=2^{<\omega}\). On the sign cube \(C=\{-1,1\}^V\), let \(m\) be fair product measure and \(r_j(y)=y_j\). For a continuous map \(\pi:K\to C\) and a Radon probability measure \(\nu\) on \(K\) with \(\pi_*\nu=m\), set
\[
 (S_\nu x)(j)=\int_K x\,(r_j\circ\pi)\,d\nu,\qquad x\in C(K),\quad j\in V .
\]
The signs \(r_j\circ\pi\) are orthonormal in \(L_2(\nu)\). Bessel's inequality puts the coefficient sequence in \(\ell_2(V)\subset c_0(V)\subset X\) and gives \(\|S_\nu\|\le1\). We will use the same \(\pi\) for every label and distinguish the operators by the measures \(\nu\).

To choose these measures, we prescribe independent sign changes with a given vector of means \(\rho=(\rho_j)_{j\in V}\in[0,1]^V\), called a bias vector. If a finite sum of two-sided multiples of source operators approximates a target operator with error less than one, Lemma~\ref{inf:matching} gives a finite-to-one matching \(h\) of target coordinates to source coordinates and a finite coloring. The next lemma chooses the bias vectors in advance so that, whatever this matching and coloring, the source biases are summable on the matched coordinates while the target still admits a choice of biases on each column.

\begin{lem}\label{inf:branches}
There are families \(\mathcal R_{\mathfrak u}\subseteq[0,1]^V\), indexed by the
free ultrafilters \({\mathfrak u}\in\omega^*\), with the following property.
Fix \(\mathfrak u\), let \({\mathfrak v}_1,\ldots,{\mathfrak v}_s\) be finitely many labels
different from \(\mathfrak u\), let \(h:V\to V\) be finite-to-one, and let
\(c:V\to\omega\) have finite range. There are pairwise disjoint infinite
sets \(D_m\subset V\), \(m\ge1\), with union \(D\), such that
\(c\) is constant on \(D\), \(h|_D\) is injective, and
\begin{equation}\label{inf:common-summability}
 \sum_{i\in h[D]}\rho_i<\infty
       \qquad(1\le l\le s,\ \rho\in\mathcal R_{{\mathfrak v}_l}).
\end{equation}
Every bias vector supported on \(D\) whose restriction to each \(D_m\) has
finite support and takes values in \([0,2^{-m}]\) belongs to
\(\mathcal R_{\mathfrak u}\).
\end{lem}

\begin{proof}
For \(x\in2^\omega\), write \(B_x=\{x|n:n<\omega\}\) for its branch of
nodes. Distinct branches meet only finitely. Enumerate all triples
\((h,c,A)\), where \(h,c\) are as above and \(A\subseteq\omega\), in a
list of length \(\cc\). At each step a new branch will be
assigned to that triple. Some other branches will be permanently
excluded from assignment.

For the current triple choose a branch \(B_b\) neither assigned nor
excluded. There is an infinite subset of \(B_b\) on which \(c\) is
constant and \(h\) is injective. Color pairs in its image according to
whether they are comparable in the tree. Apply Ramsey's theorem for pairs \cite{Ramsey} to obtain an
infinite subset \(D\) of the original domain on which \(h[D]\) is
either an antichain or a chain. In this two-color case one may
successively choose an image point and retain an infinite tail on
which all pairs with that point have one color. Infinitely many
chosen points have the same retained color, and their pairs are
monochromatic. An antichain meets each branch at most
once. An infinite chain lies on a unique branch \(B_x\).

In the antichain case retain \(D\). In the chain case, if \(x=b\), retain \(D\). If \(x\ne b\) and \(B_x\) was previously
assigned, the part of \(B_x\) used at its earlier step has already been
partitioned into columns. Thin \(D\) so that \(h[D]\) lies outside this
part, lies in one column, or meets each column at most once. At least
one of these alternatives leaves an infinite set. If \(x\ne b\) and
\(B_x\) has not been assigned, exclude it permanently if necessary.
In every case assign \(B_b\) to the current triple and partition the
resulting \(D\) into infinite columns \(D_m\), \(m\ge1\). At stage \(\alpha<\cc\) at most \(2|\alpha|<\cc\) branches
have been assigned or excluded at earlier stages, even for singular \(\cc\).

For \({\mathfrak u}\in\omega^*\), take \(\mathcal R_{\mathfrak u}\) to be the union, over the
triples with \(A\in {\mathfrak u}\), of the bias vectors supported on the corresponding
\(D\), with finite support in each \(D_m\) and biases at most \(2^{-m}\)
there. Each individual bias vector thus uses a single assigned branch.

Given \({\mathfrak u},{\mathfrak v}_1,\ldots,{\mathfrak v}_s,h,c\),
choose \(A_l\in{\mathfrak u}\setminus{\mathfrak v}_l\) and put
\(A=\bigcap_{l=1}^s A_l\). As a finite intersection of members of \(\mathfrak u\),
\(A\) belongs to \(\mathfrak u\) and is infinite because
\(\mathfrak u\) is free. Since \(A\subseteq A_l\) and \(A_l\notin{\mathfrak v}_l\),
upward closure gives \(A\notin{\mathfrak v}_l\) for each \(l\).
This single triple \((h,c,A)\) therefore serves all the source labels,
including any repetitions. The columns chosen for \((h,c,A)\) admit all required
target bias vectors. To check \eqref{inf:common-summability}, an antichain
meets the support of a source bias vector at most once. For a chain, all
branches other than its own meet it only finitely. If its branch was
assigned earlier, the thinning step for that branch applies.
A bias vector from that earlier branch vanishes outside its columns.
Its sum on any one of them is finite by the finite-support condition;
on a transversal its sum is at most \(\sum_{m\ge1}2^{-m}\).
The bound in \eqref{inf:common-summability} need only be finite for
each fixed source vector. An excluded branch contributes no bias vectors.
Finally, if the chain lies on \(B_b\) itself, only the present triple
uses that branch, and \(A\notin {\mathfrak v}_l\) for each source. This proves the
summability assertion in all cases.
\end{proof}

We next construct a measure \(\nu_{\mathfrak u}\) for each family \(\mathcal R_{\mathfrak u}\) from Lemma~\ref{inf:branches}. We first realize each bias vector as an averaging operator on \(Y=L_\infty(C,m)\).
For \(\rho\in[0,1]^V\), let \(\xi_i\) be independent signs with \(\E\xi_i=\rho_i\), and define the noise operator on \(Y\) by
\[
 P_\rho g(x)=\E\,g((x_i\xi_i)_{i\in V}).
\]
If \(x\) has law \(m\) and is independent of the signs, the perturbed point also has law \(m\). Thus \(P_\rho\) is well defined on equivalence classes and is a unital positive contraction preserving the integral. When \(\rho_i=0\), the \(i\)-th output sign is independent of the input.

To place these operators on \(K\), we represent the elements of \(Y\) as continuous functions. Let \(F\) be the Stone space of the algebra \(\mathfrak A\) of measurable subsets of \(C\) modulo \(m\)-null sets, with basic clopen sets \(\widehat b=\{t\in F:b\in t\}\). The correspondence \(\ind_b\mapsto\ind_{\widehat b}\) extends by uniform approximation to an isometric identification \(Y=C(F)\). Integration gives a Radon probability \(\lambda\) on \(F\) with \(\lambda(\widehat b)=m(b)\), so \(\lambda\) has full support. The coordinate signs define \(\pi_F:F\to C\) with \((\pi_F)_*\lambda=m\). The \(j\)-th sign on \(F\) is \(r_j\circ\pi_F\).

The construction of the measures must work on positive clopen sets as well as on the whole space. Let \(\mathcal N\) be the ideal of \(m\)-null sets on \(C\), and let \(\kappa=\operatorname{cof}(\mathcal N)\) be the least size of a subfamily cofinal under inclusion. By the order-density theorem of Cicho\'n, Kamburelis and Pawlikowski \cite[Theorem~2.5]{CKP}, there are positive elements \((b_\alpha)_{\alpha<\kappa}\) of \(\mathfrak A\) such that every nonzero element contains some \(b_\alpha\). At stage \(\alpha\) we record the dyadic events and the sets \(b_\xi\) for \(\xi\le\alpha\). Let \(E_\alpha\) be the Boolean algebra they generate, and let \(p_\alpha:F\to\operatorname{Stone}(E_\alpha)\) be restriction to \(E_\alpha\).

For each prescribed family of biases we need one map \(e:F\to\omega^*\) that realizes all its averages. The measure associated with this family will be \(e_*\lambda\).

\begin{lem}\label{inf:realization}
There are a unital positive contraction \(L:Y\to X\), an embedding \(j_0:F\to\omega^*\), and a continuous map \(\pi:K\to C\) such that \((Lg)\circ j_0=g\) for \(g\in Y\) and \(\pi j_0=\pi_F\).
With \(L,j_0,\pi\) fixed, let \(\mathcal R\subseteq[0,1]^V\) be any family. For \(\rho\in\mathcal R\), put \(L_\rho=LP_\rho\) and \(\Phi_\rho(t)=P_\rho^*\delta_t\). Give the space of probability measures on \(F\) its weak-star topology and write \(\Phi=(\Phi_\rho)_{\rho\in\mathcal R}\). There is a continuous map \(e=e_{\mathcal R}:F\to\omega^*\) satisfying
\begin{equation}\label{inf:channel-realization}
 \pi e=\pi_F,\qquad (L_\rho g)\circ e=P_\rho g
 \quad(\rho\in\mathcal R,\ g\in Y).
\end{equation}
For each \(\alpha<\kappa\), put
\[
 Z_\alpha=(p_\alpha,\Phi)[\widehat b_\alpha],\qquad
 M_\alpha=(p_\alpha,\Phi,e)[\widehat b_\alpha].
\]
The projection \(M_\alpha\to Z_\alpha\) is irreducible:
every proper closed subset of \(M_\alpha\) misses a point of \(Z_\alpha\)
under this projection. We view \(M_\alpha\) as a compact relation
over \(Z_\alpha\); a base point may have more than one point over it.
\end{lem}

\begin{proof}The proof is divided into three steps.

\noindent{\bf Step 1.} We construct the common maps \(L,j_0,\pi\). Enumerate as \((D_i)_{i\in\omega}\) the atoms of all partitions by the first \(n\) coordinates, \(n\ge1\). Dyadic averaging defines a unital positive contraction \(L:Y\to X\) by
\[
 (Lg)(i)=\frac{1}{m(D_i)}\int_{D_i}g\,dm .
\]
We claim that for every \(t\in F\) there is \(z\in\omega^*\) with \(L^*\delta_z=\delta_t\). For \(b\in t\) and \(\varepsilon>0\), put
\[
 A(b,\varepsilon)=\{i:m(D_i\cap b)>(1-\varepsilon)m(D_i)\}.
\]
Each such set is infinite. Indeed, the dyadic conditional averages of \(\ind_b\) converge in \(L_1(m)\) to \(\ind_b\) by density of finite-coordinate functions. Since \(m(b)>0\), some atom at every sufficiently fine level has average greater than \(1-\varepsilon\).
A finite intersection of these sets contains \(A(\bigwedge_j b_j,\min_j\varepsilon_j)\), since \(\bigwedge_j b_j\in t\). They therefore extend, together with the cofinite sets, to a free ultrafilter \(z\). Along \(z\), the averages of \(\ind_b\) tend to one for \(b\in t\) and to zero for \(b\notin t\), by applying the same argument to the complement. Uniform approximation by simple functions gives the claim for every \(g\in Y\).

The compact relation \(\{(t,z)\in F\times\omega^*:L^*\delta_z=\delta_t\}\) thus projects onto \(F\). Since \(\mathfrak A\) is complete, its Stone space is extremally disconnected. Gleason's projectivity theorem \cite{Gleason} gives a continuous section \(t\mapsto(t,j_0(t))\). Then \((Lg)\circ j_0=g\) for every \(g\in Y\), so \(j_0\) embeds \(F\) into \(\omega^*\). Each clopen coordinate of \(\pi_F\circ j_0^{-1}\) on \(j_0[F]\) extends to \(K\) by compactness and zero-dimensionality. Together these extensions give \(\pi:K\to C\) with \(\pi j_0=\pi_F\).

\noindent{\bf Step 2.} We construct the relations for the prescribed family \(\mathcal R\). Let \(d_\alpha=(p_\alpha,\Phi)\). Start with the compact relation
\[
 R_0=\{(t,z)\in F\times\omega^*:\ \pi z=\pi_Ft,\quad
          L_\rho^*\delta_z=\Phi_\rho(t)\ \text{for all }\rho\in\mathcal R\}.
\]
Every initial fiber \(R_0(t)\) contains \(j_0(t)\). Write
\(N_\xi(d)=\{z:(d,z)\in N_\xi\}\) for the fiber of the compact set
chosen at stage \(\xi\) below. The relation at stage \(\alpha\le\kappa\)
has fibers
\[
 R_\alpha(t)=R_0(t)\cap
 \bigcap_{\substack{\xi<\alpha\\t\in\widehat b_\xi}}
                N_\xi(d_\xi(t)).
\]
We shall maintain that each fiber is nonempty. The formula gives a
second invariant for \(\alpha<\kappa\): if \(d_\alpha(t)=d_\alpha(t')\),
then \(R_\alpha(t)=R_\alpha(t')\). Indeed, \(p_\alpha\) determines
\(\pi_F\) by the dyadic events, so the initial fibers agree. For
each \(\xi<\alpha\), the inclusion \(E_\xi\subseteq E_\alpha\)
determines \(p_\xi\) from \(p_\alpha\) and decides membership in
\(\widehat b_\xi\). Thus the same earlier fibers occur in both
intersections, including at limit stages.

Take the image of \(R_\alpha\cap(\widehat b_\alpha\times\omega^*)\)
under \((t,z)\mapsto(d_\alpha(t),z)\). This compact image projects onto
\(Z_\alpha\). Choose a minimal closed subset \(N_\alpha\) still projecting
onto \(Z_\alpha\). Such a subset exists by Zorn's lemma, since a nested
family of closed surjective subrelations has a common point in every
compact fiber. Define \(R_{\alpha+1}\) by imposing on \(R_\alpha\) the
single condition
\[
 t\in\widehat b_\alpha\quad\Longrightarrow\quad
                  (d_\alpha(t),z)\in N_\alpha .
\]
This is a closed condition because \(\widehat b_\alpha\) is clopen.
For \(t\in\widehat b_\alpha\), choose \(z\) over \(d_\alpha(t)\) in
\(N_\alpha\). By construction \(z\in R_\alpha(t')\) for some
\(t'\in\widehat b_\alpha\) with \(d_\alpha(t')=d_\alpha(t)\). The
invariant gives \(z\in R_\alpha(t)\), so \(z\) survives in the new fiber.
Outside \(\widehat b_\alpha\) the whole fiber survives. At a limit ordinal
take the intersection of the earlier relations. Each fiber is a nested
intersection of nonempty compact sets and is nonempty. This also proves
that all the restrictions have the form used in the invariant above.

\noindent{\bf Step 3.} We choose one map \(e\) for all stages. The projection \(R_\kappa\to F\) admits a continuous section by
Gleason's theorem. Let \(e\) be its second coordinate. Membership in
\(R_0\) gives \eqref{inf:channel-realization}. For each \(\alpha\) the
compact relation \(M_\alpha=(d_\alpha,e)[\widehat b_\alpha]\) is contained
in \(N_\alpha\) and still projects onto \(Z_\alpha\). By minimality it
equals \(N_\alpha\). Thus this one section has the required irreducibility
property at every stage.
\end{proof}

Keep the maps \(L,j_0,\pi\) from Lemma~\ref{inf:realization}. For each family \(\mathcal R_{\mathfrak u}\) supplied by Lemma~\ref{inf:branches}, choose a map \(e_{\mathfrak u}\) from Lemma~\ref{inf:realization}. Put \(\nu_{\mathfrak u}=(e_{\mathfrak u})_*\lambda\) and \(S_{\mathfrak u}=S_{\nu_{\mathfrak u}}\). Because \(\pi e_{\mathfrak u}=\pi_F\), the signs have law \(m\) under each \(\nu_{\mathfrak u}\). Identity \eqref{inf:channel-realization} holds for every bias vector prescribed for \(\mathfrak u\).

All these operators lie in one closed principal ideal. Let \(H_0:Y\to c_0(V)\subset X\) be the coefficient map \(H_0g=(\int_C gr_j\,dm)_{j\in V}\), put \(Q_0x=x\circ j_0\), and let \(H=H_0Q_0\). Then \(Q_0L=\Id_Y\), so \(HL=H_0\). For \(e=e_{\mathfrak u}\) or \(j_0\), put \(Q_e x=x\circ e\) and \(\nu=e_*\lambda\). Changing variables in the definition of \(S_\nu\) and using \(\pi e=\pi_F\) gives
\begin{equation}\label{inf:controlled-coefficients}
 S_\nu=H_0Q_e=H(LQ_e).
\end{equation}
In particular \(S_{(j_0)_*\lambda}=H\) and \(\ideal{S_{\mathfrak u}}\subseteq\ideal{H}\). Each \(S_{\mathfrak u}\) is weakly compact by its factorization through \(\ell_2(V)\). It sends \(r_i\circ\pi\) to the \(i\)-th unit vector for each \(i\), so it has norm one and is noncompact.

To compare the generators, we will restrict the measures representing their rows to compact subsets of \(K\). The following identity justifies this restriction after applying a positive operator.

\begin{lem}\label{inf:restriction}
Let \(B:C(K)\to C(K)\) be positive and set \(k_z=B^*\delta_z\).
For a compact set \(L_0\subset K\), a continuous scalar function \(u\)
on \(K\), and a finite signed or complex Radon measure \(\mu\) on \(K\),
\begin{equation}\label{inf:restriction-equality}
 \int_{L_0}u\,d(B^*\mu)
   =\int_K\left(\int_{L_0}u\,dk_z\right)d\mu(z).
\end{equation}
\end{lem}

\begin{proof}
It suffices by linearity to take \(u\ge0\) and \(\mu\ge0\). As \(v\)
varies over continuous functions with \(\ind_{L_0}\le v\le1\),
the functions \(z\mapsto B(uv)(z)\) form a downward directed family
of continuous functions. By regularity of each \(k_z\), their infimum
is the upper semicontinuous function \(w(z)=k_z(u\ind_{L_0})\).
Its integral equals the infimum of their integrals. Indeed, given
\(\varepsilon>0\), choose a continuous majorant \(w'\) of \(w\) with
\(\int(w'-w)\,d\mu<\varepsilon\), using regularity on the compact
space. The open sets \(\{B(uv)<w'+\varepsilon\}\) cover \(K\).
A finite subcover and the pointwise minimum of its finitely many \(v\)'s
give a single member below \(w'+\varepsilon\). Taking infima in
\(\int B(uv)\,d\mu=\int uv\,d(B^*\mu)\) and using regularity of
\(B^*\mu\) gives \eqref{inf:restriction-equality}.
\end{proof}

Write \(s_j=r_j\circ\pi\in C(K)\). Each row of \(S_{\mathfrak u}\) is the measure
\(s_j\nu_{\mathfrak u}\in C(K)^*\). For a finite real or complex Radon measure
\(\xi\) on \(K\), let \(\Pi_{\mathfrak u}\xi\) denote its absolutely continuous part
with respect to \(\nu_{\mathfrak u}\). This is a linear contraction in the total
variation norm. The functional \(\xi\mapsto\int s_j\,d(\Pi_{\mathfrak u}\xi)\) has norm at most one and takes the value \(1\) on \(s_j\nu_{\mathfrak u}\), since \(s_j^2=1\).

Applying these functionals to an approximating sum lets us match each target row with a source row.

\begin{lem}\label{inf:matching}
Let \({\mathfrak u},{\mathfrak v}_1,\ldots,{\mathfrak v}_d\in\omega^*\), with \({\mathfrak v}_l\ne {\mathfrak u}\), and suppose
\begin{equation}\label{inf:approx}
 \left\|S_{\mathfrak u}-\sum_{l=1}^d A_l S_{{\mathfrak v}_l}B_l\right\|<1 ,
 \qquad A_l,B_l\in\B(X).
\end{equation}
There are a finite-to-one map \(h:V\to V\), a finite coloring of \(V\)
and a number \(\eta>0\) with the following property. Associated to
each color are a single \({\mathfrak v}\in\{{\mathfrak v}_1,\dots,{\mathfrak v}_d\}\), a positive operator
\(B\in\B(X)\), a compact set \(L_0\subset e_{\mathfrak u}[F]\) with
\((B^*\nu_{\mathfrak v})|_{L_0}\ll\nu_{\mathfrak u}\), and a sign \(\sigma\).
For every \(j\) of this color,
\begin{equation}\label{inf:witness}
 \int_K \sigma s_{h(j)}(z)
       \left(\int_{L_0}s_j(y)\,dk_z(y)\right)d\nu_{\mathfrak v}(z)\ge\eta,
 \qquad k_z=B^*\delta_z .
\end{equation}
\end{lem}

\begin{proof}
	We divide the proof into three steps.
	
\noindent{\bf Step 1.} We express the row estimate in terms of the source measures.
Let \(R\) be the sum in \eqref{inf:approx} and put
\(\varepsilon=1-\|S_{\mathfrak u}-R\|>0\). The row test gives
\(\left|\int s_j\,d(\Pi_{\mathfrak u} R^*\delta_j)\right|\ge\varepsilon\) for every
\(j\). Here \(\delta_j\) is evaluation at the output coordinate \(j\).
The intermediate operator \(S_{{\mathfrak v}_l}B_l\) takes values in \(c_0(V)\).
Represent \((\delta_j A_l)|_{c_0(V)}\) by a sequence
\((a_{jli})_{i\in V}\in\ell_1(V)\) with
\(\sum_i|a_{jli}|\le\|A_l\|\). In the bilinear dual pairing this gives
\[
 R^*\delta_j=\sum_{l=1}^d\sum_{i\in V}
          a_{jli}\,B_l^*(s_i\nu_{{\mathfrak v}_l}).
\]
The \(l\)th inner series converges absolutely in variation norm:
each measure before multiplication by \(a_{jli}\) has norm at most
\(\|B_l\|\). Thus \(\Pi_{\mathfrak u}\) applies termwise.

\noindent{\bf Step 2.} We find a positive right factor and a source coordinate
for each target coordinate. For each \(l\), take the
coordinate measures \(B_l^*\delta_t\), \(t\in V\), of norm at most
\(\|B_l\|\). Apply the Jordan decomposition to their real and imaginary
parts. Each of the resulting four families \((\beta_t)_{t\in V}\)
consists of positive measures of mass at most \(\|B_l\|\) and defines
a single positive operator \(x\mapsto(\int_K x\,d\beta_t)_{t\in V}\)
from \(C(K)\) into \(\ell_\infty(V)=X\). Their combination with
coefficients \(1,-1,i,-i\) is \(B_l\), by equality on every output
coordinate. Over the real field two families suffice. This construction
is made once for each \(l\), before selecting any witness row \(j\).
By \eqref{inf:approx} we have \(\sum_l\|A_l\|>0\).
Choose \(0<2\eta<\varepsilon/(4\sum_l\|A_l\|)\).
For each \(j\), choose an index \(l\), a positive operator \(B\) from
the decomposition of \(B_l\), and a coordinate \(i\in V\) such that
\begin{equation}\label{inf:single-row}
 \left|\int_K s_j\,d\Pi_{\mathfrak u}\big(B^*(s_i\nu_{{\mathfrak v}_l})\big)\right|>2\eta .
\end{equation}
Otherwise the row test on \(R\) would have modulus at most
\(4(2\eta)\sum_l\|A_l\|<\varepsilon\).
For a positive \(B\), the measure \(B^*(s_i\nu_{{\mathfrak v}_l})\)
is a difference of positive measures. Consequently the scalar in
\eqref{inf:single-row} is real, even for complex multipliers in
\eqref{inf:approx}. The signs \(s_j\) are orthonormal in \(L_2(\nu_{\mathfrak u})\), because
\(\pi_*\nu_{\mathfrak u}=(\pi e_{\mathfrak u})_*\lambda=m\).
Fix \(l,B,i\) and write \(\Pi_{\mathfrak u}(B^*(s_i\nu_{{\mathfrak v}_l}))=g\nu_{\mathfrak u}\).
For \(g_M=g\ind_{\{|g|\le M\}}\in L_2(\nu_{\mathfrak u})\), Bessel's inequality gives
\[
 \sum_{j\in V}\left|\int s_jg_M\,d\nu_{\mathfrak u}\right|^2\le\|g_M\|_2^2,
 \qquad
 \limsup_{j\to\infty}\left|\int s_jg\,d\nu_{\mathfrak u}\right|
 \le\|g-g_M\|_1\xrightarrow[M\to\infty]{}0 .
\]
Here \(j\to\infty\) means that \(j\) leaves every finite subset of \(V\).

\noindent{\bf Step 3.} We choose one compact set for each of the finitely
many pairs \(l,B\) and obtain the finite-to-one matching. Put
\(\theta=B^*\nu_{{\mathfrak v}_l}\). Choose a \(\nu_{\mathfrak u}\)-null Borel carrier \(N\) of the singular part
of \(\theta\) and put \(G=e_{\mathfrak u}[F]\setminus N\). Then \(\theta|_G=\Pi_{\mathfrak u}\theta\)
and \(\nu_{\mathfrak u}(K\setminus G)=0\). By regularity choose a compact
\(L_0\subseteq G\) with \(\theta(G\setminus L_0)<\eta\). For
\(\xi_i=B^*(s_i\nu_{{\mathfrak v}_l})\), positivity gives \(|\xi_i|\le\theta\), so
\[
 \Pi_{\mathfrak u}\xi_i=\xi_i|_G,\qquad
 \left|\int s_j\,d(\Pi_{\mathfrak u}\xi_i)-\int_{L_0}s_j\,d\xi_i\right|
 \le\theta(G\setminus L_0)<\eta \qquad(i,j\in V).
\]
For a triple satisfying \eqref{inf:single-row} the integral over
\(L_0\) has modulus greater than \(\eta\). It is real since \(B\)
is positive and both sign functions are real-valued.
Taking its sign \(\sigma\) gives \eqref{inf:witness} by
Lemma~\ref{inf:restriction}. For each \(j\), fix such a witness, put
\(h(j)=i\), and use \((l,B,\sigma)\) as its color. For fixed \(i\), the Bessel
estimate and truncation above show that \eqref{inf:single-row} can
hold for only finitely many \(j\) for each fixed \(l,B\). There are
finitely many such pairs. Hence \(h^{-1}(\{i\})\) is finite,
regardless of how a witness is selected when several are available.
\end{proof}

Lemma~\ref{inf:matching} turns an approximation with error less than one into a uniform positive correlation on matched coordinates. To test this bound we need a single block selection for the clopen events in \(E_\alpha\). The cardinality hypothesis of the next lemma holds because \(E_\alpha\) has at most \(\max(\aleph_0,|\alpha|)<\kappa\) elements. Its generators are the dyadic events and the \(b_\xi\) for \(\xi\le\alpha\), and \(\kappa\) is uncountable since a countable union of null sets cannot contain every singleton of \(C\).

\begin{lem}\label{inf:common-block}
Let \(\mathcal H\) be a family of cardinality less than
\(\operatorname{cof}(\mathcal N)\). For \(a\in\mathcal H\), \(n\ge1\)
and \(k\in\omega\), let \(c_{a,n,k}\ge0\). Suppose that
\(\sum_k c_{a,n,k}^2\le A_n<\infty\) for every \(a,n\).
There is one function \(f:\N\to\omega\) such that for every
\(a\in\mathcal H\) and every \(N\ge1\) there is \(n\ge N\) with
\(c_{a,n,f(n)}\le 1/n\).
\end{lem}
\begin{proof}
Put \(w_n=\max\{n,\lceil n^2 A_n\rceil\}\). For each \(a\) the
finite sets \(D_a(n)=\{k:c_{a,n,k}>1/n\}\) have size at most \(w_n\).
We use the localization characterization of \(\operatorname{cof}(\mathcal N)\)
given in Bartoszy\'nski and Judah \cite[Theorem~2.3.9]{BJ} and stated
for variable widths by Fischer and Mej\'ia \cite[\S2.1]{FM}. Namely,
for any integer widths \(w_n\to\infty\), this cardinal is the least
size of a family of sequences of finite sets (slaloms) with \(n\)th
set of size at most \(w_n\), such that each \(g\in\omega^\omega\)
is captured by some single slalom \((E_n)\): \(g(n)\in E_n\) for
all sufficiently large \(n\). Our family has smaller cardinality,
so there is one \(f\) which, for each \(a\), satisfies
\(f(n)\notin D_a(n)\) infinitely often.
\end{proof}

Lemma~\ref{inf:branches} gives summable source biases on the matched coordinates and lets us choose the target biases on each column. We use the common block selection to show that the positive lower bound from Lemma~\ref{inf:matching} cannot hold on these columns.

\begin{prop}\label{inf:incompatible}
For each \(\xi\in\{\mathfrak u,\mathfrak v\}\), let \(e_\xi:F\to\omega^*\) satisfy
\eqref{inf:channel-realization} for \(\mathcal R_\xi\), and put
\(\nu_\xi=(e_\xi)_*\lambda\). Assume that for the source \(\mathfrak v\) each
projection \(M_\alpha^{\mathfrak v}\to Z_\alpha^{\mathfrak v}\) constructed in
Lemma~\ref{inf:realization} is irreducible, where the relation
\(M_\alpha^{\mathfrak v}\) is formed with this choice of \(e_{\mathfrak v}\).
Let \(D=\bigcup_{\ell\ge1}D_\ell\)
be a union of disjoint infinite subsets of \(V\). Suppose that
\(h:D\to V\) is one-to-one and that
\begin{enumerate}
\item \(\sum_{i\in h[D]}\rho_i<\infty\) for every \(\rho\in\mathcal R_{\mathfrak v}\),
\item \(\mathcal R_{\mathfrak u}\) contains every bias vector supported on \(D\) that is
finitely supported on each \(D_\ell\) and satisfies
\(0\le\rho_j\le 2^{-\ell}\) for \(j\in D_\ell\).
\end{enumerate}
Let \(B:C(K)\to C(K)\) be positive, put \(k_z=B^*\delta_z\) and
\(\theta=B^*\nu_{\mathfrak v}\), and let \(L_0\subset e_{\mathfrak u}[F]\) be compact with
\(\theta|_{L_0}\ll\nu_{\mathfrak u}\). There are no \(\sigma\in\{-1,1\}\) and
\(\eta>0\) for which
\begin{equation}\label{inf:analytic-correlation}
 \int_F \sigma (r_{h(j)}\circ\pi_F)(t)
    \left(\int_{L_0}s_j(y)\,dk_{e_{\mathfrak v}(t)}(y)\right)
    d\lambda(t)\ \ge\ \eta
    \qquad(j\in D).
\end{equation}
\end{prop}

\begin{proof}
Assume \eqref{inf:analytic-correlation}. We obtain a contradiction in three steps. Throughout, \(M_\alpha,Z_\alpha\) denote the relation and
base for the source \(\mathfrak v\).

\noindent{\bf Step 1.} We find \(b=b_\alpha\) and \(t_0>0\), and construct
finite blocks \(J_{nk}\) with a sign test on each block. On \(\widehat b\),
the mass these tests give to points with block average below \(t_0\)
will tend to zero as \(n\to\infty\), uniformly in \(k\).
Let \(X_j\) be the integrand in \eqref{inf:analytic-correlation}.
It is real-valued over either scalar field, since \(B\) is positive.
It is also Borel: writing \(s_j\) as a difference of its positive and negative parts,
the two compact-set kernel integrals are upper semicontinuous by the
proof of Lemma~\ref{inf:restriction}. Then \(|X_j|\le M=\|B\|\) and \(\int_F X_j\,d\lambda\ge\eta\).
Pullback by \(\pi_F\) identifies the completed measure algebras of \(C\) and \(F\). For every cylinder \(A\subset C\), its pullback is the clopen set \(\widehat{[A]}\). Thus \(\lambda(\widehat b\triangle\pi_F^{-1}(A))=m(b\triangle[A])\) for every \(b\in\mathfrak A\). Cylinders approximate \(b\) in measure, and clopen sets approximate every \(\lambda\)-measurable set by regularity. This allows us to use the kernel integrals \(X_j\) on \(F\) together with conditional averages of signs on \(C\).
Passing first to a subsequence in each \(D_\ell\) and then to a subsequence of the columns, we obtain \(X_j\rightharpoonup
v_\ell\) within each retained column and \(v_\ell\rightharpoonup v\),
in the real Hilbert space \(L_2(\lambda;\mathbb R)\). Indeed, each
sequence is bounded and lies in its separable closed linear span, whose
bounded balls are weakly sequentially compact. Since \(\int_F v\,d\lambda\ge\eta\), choose
\(t_0>0\) with \(\lambda\{v\ge2t_0\}>0\). By order density choose
\(b=b_\alpha\le [\{v\ge2t_0\}]\) in the measure algebra, and put
\(K_b=e_{\mathfrak v}[\widehat b]\).

Thin \(v_\ell-v\) and each sequence \(X_j-v_\ell\) successively. For each retained weakly null sequence \((y_u)\), choose its terms so
that \(|\langle y_u,y_w\rangle|\le2^{-u-w}\) for \(u\ne w\). Since \(\|y_u\|_2\le2M\), every nonempty finite set
\(A\) of retained indices satisfies
\[
 \left\|\sum_{u\in A}y_u\right\|_2^2
 \le 4M^2|A|+\sum_{u\ne w}2^{-u-w}
 \le (4M^2+1)|A| .
\]
Thus \(C_0=4M^2+1\) suffices for all block sums below.

Partition the retained columns into disjoint groups \(G_n\) of size
\(s_n=n^2\), \(n\ge1\). Using the original column indices \(\ell\), set
\(a_n=\min_{\ell\in G_n}2^{-\ell}\). Take an integer \(d_n\ge\max\{n^2,n^2/(s_na_n^2)\}\) and put
\(m_n=s_nd_n\), so \(a_n^2m_n\ge n^2\).
Fix an enumeration of \(I=h[D]\) and let \(I_n\) denote its first
\(n\) elements. For each \(n\), injectivity of \(h\) and finiteness of \(I_n\)
allow us to choose pairwise disjoint blocks
\(J_{nk}\subseteq\bigcup_{\ell\in G_n}D_\ell\), \(k\in\omega\), of
retained coordinates, with \(|J_{nk}\cap D_\ell|=d_n\) for every
\(\ell\in G_n\) and \(h[J_{nk}]\cap I_n=\varnothing\).
Put \(\overline X_{nk}=m_n^{-1}\sum_{j\in J_{nk}}X_j\). Applying the
preceding square-norm estimate within each column gives an error at
most \(\sqrt{C_0/d_n}\) when its mean is replaced by \(v_\ell\).
Averaging these errors by the triangle inequality, and applying the
same estimate to the \(s_n\) vectors \(v_\ell-v\), gives
\begin{equation}\label{inf:two-averages}
 \|\overline X_{nk}-v\|_2
 \le \sqrt{C_0}\big(d_n^{-1/2}+s_n^{-1/2}\big).
\end{equation}
Since \(v\ge 2t_0\) almost everywhere on \(\widehat b\), the sets
\(B_{nk}=\widehat b\cap\{\overline X_{nk}<t_0\}\) satisfy, uniformly in \(k\),
\[
 \lambda(B_{nk})\le t_0^{-2}\|\overline X_{nk}-v\|_2^2
 \le \delta_n:=\frac{C_0}{t_0^2}(d_n^{-1/2}+s_n^{-1/2})^2
 \longrightarrow0 .
\]

Choose a measurable set \(B^C_{nk}\subset C\) representing \(B_{nk}\) under this identification, so that
\(\lambda(B_{nk}\triangle\pi_F^{-1}(B^C_{nk}))=0\).
For a sign vector \(u\in\{-1,1\}^{J_{nk}}\) define a function on \(C\) by
\begin{equation}\label{inf:analytic-match}
 Z_{nk}^{u}=2^{m_n}\ind_{\{r_{h(j)}=u_j\ (j\in J_{nk})\}} .
\end{equation}
Averaging over all choices of \(u\) gives
\[
 2^{-m_n}\sum_u Z_{nk}^{u}=1,\qquad
 2^{-m_n}\sum_u\int_{B^C_{nk}} Z_{nk}^{u}\,dm
 =m(B^C_{nk})=\lambda(B_{nk})\le\delta_n .
\]
Choose \(u^{nk}\) with \(\int_{B^C_{nk}}Z_{nk}^{u^{nk}}\,dm\le\delta_n\)
and write \(Z_{nk}=Z_{nk}^{u^{nk}}\).

\noindent{\bf Step 2.} We select one block from each group. In every
nonempty open subset of \(M_\alpha\) we will find points where the signs
match and the selected block has average at least \(t_0\), for
arbitrarily large indices \(n\). Let \(\mathcal D_n\) be the
sigma-field generated by the coordinates
in \((V\setminus I)\cup I_n\). For fixed \(n\), conditional on these
coordinates, the variables \(Z_{nk}-1\) are pairwise orthogonal and
have squared norm \(2^{m_n}-1\), since distinct blocks match
disjoint sets of fair signs. Write \(H_a=\ind_{a\cap b}\).
For almost every fixed value of the \(\mathcal D_n\)-coordinates,
the functions \((Z_{nk}-1)/\sqrt{2^{m_n}-1}\) are orthonormal on
the remaining coordinates. Bessel's inequality on this fiber gives
\[
 \sum_k\big|\E[H_a(Z_{nk}-1)\mid\mathcal D_n]\big|^2
 \le (2^{m_n}-1)\E[H_a\mid\mathcal D_n].
\]
Integrating gives, for every \(a\in E_\alpha\),
\begin{equation}\label{inf:conditional-blocks}
 \sum_k\big\|{\E}
 [\ind_{a\cap b}(Z_{nk}-1)\mid\mathcal D_n]\big\|_2^2
 \le 2^{m_n}m(a\cap b).
\end{equation}
Apply Lemma~\ref{inf:common-block} with \(\mathcal H=E_\alpha\),
\(A_n=2^{m_n}\), and \(c_{a,n,k}\) equal to the \(L_1(m)\) norm of
the conditional expectation in \eqref{inf:conditional-blocks}.
The required square-sum bound follows from \(\|\cdot\|_1\le\|\cdot\|_2\)
on this probability space. Thus there is a single \(f\) such that, for
each \(a\in E_\alpha\), arbitrarily large \(n\) satisfy
\begin{equation}\label{inf:chosen-f}
 \big\|{\E}
 [\ind_{a\cap b}(Z_{n,f(n)}-1)\mid\mathcal D_n]\big\|_1
 \le 1/n .
\end{equation}

The norm in \eqref{inf:chosen-f} gives a bound uniform over all the
tests measurable for \(\mathcal D_n\): at each such good \(n\),
\[
 \sup_{U\in\mathcal D_n}
 \left|\int_U H_a\bigl(Z_{n,f(n)}-1\bigr)\,dm\right|
 \le \big\|\E[H_a(Z_{n,f(n)}-1)\mid\mathcal D_n]\big\|_1
 \le 1/n.
\]
In particular \(f\) was chosen using only the clopen events of
\(E_\alpha\). The finitely many observations specifying a given
neighborhood will enter through a choice of \(U\) after \(f\) is fixed.

It remains to prove density for this choice of \(f\). For a tail
starting at \(N\), we seek points represented by \(t\in\widehat b\) with
\begin{equation}\label{inf:dense-matches}
 Z_{n,f(n)}(\pi_F(t))>0,\qquad \overline X_{n,f(n)}(t)\ge t_0
 \quad\text{for some }n\ge N
\end{equation}
in every nonempty relatively open subset \(U\) of \(M_\alpha\). Write \(\operatorname{pr}:M_\alpha\to Z_\alpha\) for the projection in Lemma~\ref{inf:realization}. By irreducibility, \(Z_\alpha\setminus\operatorname{pr}(M_\alpha\setminus U)\) is a nonempty open set whose full inverse image lies in \(U\).
Choose a nonempty basic open set inside this complement. Its inverse image suffices for the density argument. This basic set specifies a clopen event \(a\in E_\alpha\) and finitely many conditions \(P_{\rho_q}g_q\in J_q\), where \(\rho_q\in\mathcal R_{\mathfrak v}\) and each \(J_q\) is a real open interval. The functions \(g_q\in C(F)\) may be taken real-valued because real continuous tests determine the weak-star topology on positive measures over either scalar field. Fix a point in this basic set. Around the value of each observation at that point choose bounded open intervals \(J_q^-,J_q^0\) with
\(\overline{J_q^-}\subset J_q^0\) and \(\overline{J_q^0}\subset J_q\).
Write \(O^-\) and \(O\) for the events defined just by the observations
in \(J_q^-\) and \(J_q\), respectively, using the identification of
measure algebras above. The preimage of the smaller neighborhood is
relatively open and nonempty in \(\widehat a\cap\widehat b\), so
full support gives \(u=m(a\cap b\cap O^-)>0\).

For each of these observations, put \(\rho_i^{(n)}=0\) on
\(I\setminus I_n\) and \(\rho_i^{(n)}=\rho_i\) elsewhere. Couple the
two noise vectors \(\xi,\xi^{(n)}\) coordinatewise, with disagreement
probability \(\rho_i/2\) on each changed coordinate. The union bound gives
\[
 \|P_\rho g-P_{\rho^{(n)}}g\|_\infty
 \le 2\|g\|_\infty\,\mathbb P(\xi\ne\xi^{(n)})
 \le \|g\|_\infty\sum_{i\in I\setminus I_n}\rho_i\longrightarrow0 .
\]
For each \(m\)-distributed input independent of the noises, both
outputs have law \(m\). Taking bounded representatives and then their
essential norms gives the stated \(L_\infty(m)\) estimate. The truncated
observations are \(\mathcal D_n\)-measurable since the discarded input
coordinates are multiplied by independent fair signs. Choose measurable
versions and put
\[
       U_n=\bigcap_q\{P_{\rho_q^{(n)}}g_q\in J_q^0\}\in\mathcal D_n .
\]
The positive margins between the nested intervals and uniform
approximation in essential norm give \(O^-\subseteq U_n\subseteq O\)
modulo null sets for all sufficiently large \(n\). Only \(U_n\) must
be \(\mathcal D_n\)-measurable. The separate event \(a\cap b\) enters
the estimate through \(H_a\).

Fix the basic neighborhood and a tail index \(N\). For its event \(a\),
choose \(n\ge N\) satisfying \eqref{inf:chosen-f}, beyond the truncation
threshold for its finitely many observations, and large enough that
\(1/n+\delta_n<u\). Put \(k=f(n)\) and recall \(H_a=\ind_{a\cap b}\). The smaller box has
measure \(u\) inside \(a\cap b\), so \(\int H_a\ind_{U_n}\,dm\ge u\).
Since \(U_n\in\mathcal D_n\),
\begin{align*}
 \int H_a\ind_{U_n} Z_{nk}\,dm
 &=\int H_a\ind_{U_n}\,dm
   +\int_{U_n}\E[H_a(Z_{nk}-1)\mid\mathcal D_n]\,dm
 \ge u-1/n,\\
 \int H_a\ind_{U_n\setminus B^C_{nk}} Z_{nk}\,dm
 &\ge u-1/n-\int_{B^C_{nk}}Z_{nk}\,dm
 \ge u-1/n-\delta_n>0
\end{align*}
for this choice of \(n\).
Choose measurable representatives \(A_a,A_b\subset C\) of \(a,b\). Since \(Z_{nk}\) is \(2^{m_n}\) times an indicator, the last integral equals \(2^{m_n}m(E)\), where
\[
 E=(A_a\cap A_b\cap U_n\cap\{Z_{nk}>0\})\setminus B^C_{nk}.
\]
Thus \(\lambda(\pi_F^{-1}(E))=m(E)>0\). Almost every \(t\) in this pullback lies in \(\widehat a\cap\widehat b\), lies outside \(B_{nk}\), and satisfies the prescribed observation conditions. For the first two assertions use the representatives of \(a,b\) and the defining property of \(B^C_{nk}\). For the last, use \(U_n\subseteq O\) modulo null sets and the finitely many observations defining \(O\).
Choose such a \(t\). Then \(Z_{nk}(\pi_F(t))>0\), and the definition of \(B_{nk}\) gives \(\overline X_{nk}(t)\ge t_0\). The point \((p_\alpha(t),\Phi(t),e_{\mathfrak v}(t))\) lies in the prescribed open subset of \(M_\alpha\), as required in \eqref{inf:dense-matches}. The choice of \(f\) is common to all
neighborhoods. The good indices in \eqref{inf:chosen-f} may depend on
\(a\), and the truncation threshold on the finitely many observations.

\noindent{\bf Step 3.} We use these blocks to construct continuous functions
\(0\le T_N\le1\) whose integrals tend to zero against \(\nu_{\mathfrak u}\)
but stay bounded away from zero against \(\theta|_{L_0}\). This will
contradict \(\theta|_{L_0}\ll\nu_{\mathfrak u}\).
Write \(J_n=J_{n,f(n)}\) and use the signs
\(\gamma_j=\sigma u_j^{n,f(n)}\) for \(j\in J_n\). Put
\[
 g_n=m_n^{-1}\sum_{j\in J_n}\gamma_j r_j,\qquad
 V_n=\{g_n>t_0/(2M)\},\qquad
 W_n=\{g_n>a_nt_0/(4M)\}.
\]
Both events are clopen in \(C\). At a witness \(t\) in
\eqref{inf:dense-matches}, for \(z=e_{\mathfrak v}(t)\) we have
\[
 \int_{L_0}g_n(\pi y)\,dk_z(y)=\overline X_{n,f(n)}(t)\ge t_0,
 \qquad k_z(L_0\cap\pi^{-1}V_n)\ge t_0/2 .
\]
The mass estimate follows from \(g_n\le1\) and \(k_z(K)\le M\).

Set \(\rho=\sum_n a_n\ind_{J_n}\). For \(\ell\in G_n\),
\(|J_n\cap D_\ell|=d_n\) and \(a_n\le2^{-\ell}\).
The groups \(G_n\) are disjoint, so hypothesis (2) gives \(\rho\in\mathcal R_{\mathfrak u}\).
Under \(m\), the \(m_n\) signed coordinates in \(g_n\) are independent,
with mean zero and variance one. Thus \(g_n\) has variance \(1/m_n\).
Put \(t_n=a_nt_0/(4M)\), the threshold defining \(W_n\). Chebyshev's
inequality gives
\[
 m(W_n)\le (m_n t_n^2)^{-1}
 \le (4M/t_0)^2 n^{-2},
\]
where the last inequality uses \(a_n^2m_n\ge n^2\).
In particular \(\sum_n m(W_n)<\infty\). For each fixed input
\(x\in V_n\), the noisy output average has mean
\(a_ng_n(x)>2t_n\) and variance at most \(1/m_n\), since the
noise signs are independent. An output outside \(W_n\) differs
from that mean by at least \(t_n\). The same variance estimate gives
\(P_\rho\ind_{W_n}(x)\ge1-(4M/t_0)^2n^{-2}\), uniformly for
\(x\in V_n\). This is at least \(1/2\) for all sufficiently large \(n\).

In the standard probability algebra put
\(u_N=\ind_{\bigcup_{n\ge N}W_n}\), and in \(C(K)\) take
\(T_N=L_\rho u_N\). The realization identity on \(e_{\mathfrak u}[F]\) gives
\[
 0\le T_N\le1,\qquad
 \int T_N\,d\nu_{\mathfrak u}=\int P_\rho u_N\,dm=\int u_N\,dm\longrightarrow0 .
\]
Fix \(N\). For all sufficiently large \(n\ge N\), the inequality
\(P_\rho u_N\ge1/2\) holds \(m\)-almost everywhere on \(V_n\).
In \(C(F)\), the continuous representative of \(P_\rho u_N\) thus has
this lower bound \(\lambda\)-almost everywhere on \(\pi_F^{-1}V_n\).
That set is clopen and \(\lambda\) has full support, so a failure of
the bound at any point would give a relatively open set of positive
measure on which it fails. The realization identity
\(T_N\circ e_{\mathfrak u}=P_\rho u_N\), together with \(\pi e_{\mathfrak u}=\pi_F\), gives
the pointwise bound \(T_N\ge1/2\) on \(e_{\mathfrak u}[F]\cap\pi^{-1}V_n\).

Now apply \eqref{inf:dense-matches} to a tail beyond this threshold.
On the source relation, the projections \(z=e_{\mathfrak v}(t)\) of its witnesses
are dense in \(K_b=e_{\mathfrak v}[\widehat b]\). For each such \(z\), the target
set \(L_0\cap\pi^{-1}V_n\) lies inside \(e_{\mathfrak u}[F]\) and has
\(k_z\)-mass at least \(t_0/2\). Consequently
\(\int_{L_0}T_N\,dk_z\ge t_0/4\) on that dense subset of \(K_b\).
Since \(T_N\ge0\) is continuous and \(L_0\) is compact,
Lemma~\ref{inf:restriction} and its proof give upper semicontinuity
of \(z\mapsto\int_{L_0}T_N\,dk_z\) on \(K\).
Its superlevel set at \(t_0/4\) is closed. We have proved
\[
 \int_{L_0}T_N\,dk_z\ge t_0/4
 \qquad(z\in K_b,\ N\ge1).
\]
Since \(\nu_{\mathfrak v}=(e_{\mathfrak v})_*\lambda\) and \(K_b=e_{\mathfrak v}[\widehat b]\), we have \(\nu_{\mathfrak v}(K_b)\ge\lambda(\widehat b)>0\). Integrating the bound against \(\nu_{\mathfrak v}\) and using
Lemma~\ref{inf:restriction} with \(u=T_N\) and \(\mu=\nu_{\mathfrak v}\)
gives, for every \(N\),
\[
 \int_{L_0} T_N\,d\theta
 \ge (t_0/4)\nu_{\mathfrak v}(K_b)
 \ge (t_0/4)\lambda(\widehat b)>0 .
\]
On the other hand, write \(\theta|_{L_0}=w\,\nu_{\mathfrak u}\)
with \(w\ge0\) integrable. Since \(0\le T_N\le1\), for each \(a>0\)
\[
 \int_{L_0}T_N\,d\theta
 \le a\int T_N\,d\nu_{\mathfrak u}
      +\int_{\{w>a\}} w\,d\nu_{\mathfrak u}.
\]
The first term tends to zero as \(N\to\infty\), and the second
tends to zero as \(a\to\infty\). This contradicts the uniform
positive lower bound.
\end{proof}

\Needspace{10\baselineskip}
Proposition~\ref{inf:incompatible} rules out the row estimates that an approximation with error less than one would require. This gives the distance from each generator to the closed ideal generated by the others.

\begin{thm}\label{inf:separation}
There are norm-one, noncompact, weakly compact operators
\((S_{\mathfrak u})_{{\mathfrak u}\in\omega^*}\) on \(X\) such that, for every \(\mathfrak u\),
\[
 \ideal{S_{\mathfrak u}}\subsetneq\ideal{H},\qquad
 \dist\!\left(S_{\mathfrak u},\ideal{\{S_{\mathfrak v}:{\mathfrak v}\in\omega^*,\ {\mathfrak v}\ne {\mathfrak u}\}}\right)=1.
\]
Every operator in \(\ideal{H}\) is finitely strictly singular.
\end{thm}
\begin{proof}
Take the family \(S_{\mathfrak u}\) constructed from Lemmas~\ref{inf:branches} and~\ref{inf:realization}. If a finite sum with source labels \({\mathfrak v}_l\ne {\mathfrak u}\)
approximates \(S_{\mathfrak u}\) within distance less than one, Lemma~\ref{inf:matching}
gives a finite coloring and a finite-to-one map \(h\). Apply
Lemma~\ref{inf:branches} to both and to the full list of source labels.
Its set \(D\) is monochromatic, so the same \({\mathfrak v},B,L_0,\sigma\)
satisfy \eqref{inf:witness} for every \(j\in D\). Changing variables
\(z=e_{\mathfrak v}(t)\) in that inequality and using \(\pi e_{\mathfrak v}=\pi_F\) gives
\eqref{inf:analytic-correlation}.
The columns of \(D\) were chosen after both the coloring and \(h\).
They therefore give injectivity of \(h|_D\), summability for every
bias vector of the selected source, and membership in the target
family for every admissible vector on the columns. These are precisely
the hypotheses needed for Proposition~\ref{inf:incompatible}.
For the chosen \(e_{\mathfrak v}\), Lemma~\ref{inf:realization} also gives
irreducibility of every source projection \(M_\alpha^{\mathfrak v}\to Z_\alpha^{\mathfrak v}\).
Proposition~\ref{inf:incompatible} therefore rules out
\eqref{inf:analytic-correlation}.

Since \(\B(X)\) is unital, the linear span of all two-sided
multiples of the excluded-label generators is their algebraically
generated two-sided ideal. Its norm closure is
\(J_{\mathfrak u}=\ideal{\{S_{\mathfrak v}:{\mathfrak v}\ne {\mathfrak u}\}}\).
If an element of \(J_{\mathfrak u}\) lay at distance less than one
from \(S_{\mathfrak u}\), a sufficiently close finite sum would also
lie at distance less than one, contradicting the preceding argument. Thus
\[
 1\le\dist(S_{\mathfrak u},J_{\mathfrak u})\le\|S_{\mathfrak u}\|=1 .
\]
By \eqref{inf:controlled-coefficients}, every \(S_{\mathfrak v}\) belongs to
\(\ideal{H}\). For \({\mathfrak v}\ne {\mathfrak u}\), \(\ideal{S_{\mathfrak v}}\subseteq J_{\mathfrak u}\) and
\(S_{\mathfrak u}\in\ideal{H}\setminus J_{\mathfrak u}\), so \(\ideal{S_{\mathfrak v}}\subsetneq\ideal{H}\).

Let \(Gx=(\int_C (Q_0x)r_j\,dm)_{j\in V}\).
Bessel's inequality makes \(G:X\to\ell_2(V)\) bounded, and
\(H=i\,u_V G\), where \(u_V:\ell_2(V)\to c_0(V)\) and \(i:c_0(V)\to X\)
are the natural inclusions. In particular each \(S_{\mathfrak u}=H L Q_{e_{\mathfrak u}}\)
factors through \(u_V\). Corollary~\ref{cor:fss-factor} applied to \(H\)
gives finite strict singularity throughout \(\ideal{H}\).
\end{proof}

To transfer the distance estimate in Theorem~\ref{inf:separation}, we embed \(X\) isometrically into \(X_\infty\) and compress operators back to \(X\) by a contraction.

\begin{cor}\label{inf:lebesgue-transfer}
On \(X_\infty=L_\infty[0,1]\) there is a family
\((\widetilde S_{\mathfrak u})_{\mathfrak u\in\omega^*}\) of norm-one,
noncompact, weakly compact operators, contained in one closed principal
ideal consisting of finitely strictly singular operators, such that
\[
 \dist\!\left(\widetilde S_{\mathfrak u},
    \ideal{\{\widetilde S_{\mathfrak v}:\mathfrak v\ne\mathfrak u\}}\right)=1
 \qquad(\mathfrak u\in\omega^*).
\]
\end{cor}
\begin{proof}
To transfer the distance without changing its value, partition \([0,1]\) up to a null set into measurable sets
\((E_i)_{i\in V}\) of positive Lebesgue measure. Define contractions
\[
 j_\infty:X\to X_\infty,\quad (j_\infty x)|_{E_i}=x_i,\qquad
 q_\infty:X_\infty\to X,\quad
 (q_\infty f)_i=|E_i|^{-1}\int_{E_i} f(t)\,dt .
\]
Then \(q_\infty j_\infty=\Id_X\). Put \(\widetilde T=j_\infty Tq_\infty\)
for \(T\in\B(X)\) and \(\Theta(A)=q_\infty A j_\infty\) for
\(A\in\B(X_\infty)\). For any \(\mathcal S\subseteq\B(X)\), let
\(\mathcal J\) be its generated closed ideal in \(\B(X)\) and
\(\widetilde{\mathcal J}\) the closed ideal generated by the
\(\widetilde S\), \(S\in\mathcal S\), in \(\B(X_\infty)\). The lift
is a contractive algebra homomorphism, so it sends \(\mathcal J\) into
\(\widetilde{\mathcal J}\). In the other direction, even for arbitrary
\(A,B\in\B(X_\infty)\),
\[
 \Theta(A\widetilde S B)=(q_\infty A j_\infty)\,S\,(q_\infty B j_\infty)
 \in\mathcal J\qquad(S\in\mathcal S).
\]
Thus \(\Theta(\widetilde{\mathcal J})\subseteq\mathcal J\). Both maps
are contractions and \(\Theta(\widetilde T)=T\), giving
\(\dist(\widetilde T,\widetilde{\mathcal J})=\dist(T,\mathcal J)\).
Apply this equality to the family of all labels other than
\(\mathfrak u\) in Theorem~\ref{inf:separation}. The lift is isometric
and preserves weak compactness; compactness of a lift would imply
compactness of its compression. Finally all the lifts lie in the
ideal generated by \(\widetilde H=j_\infty H q_\infty\). This operator
still factors through \(u_V:\ell_2(V)\to c_0(V)\), so
Corollary~\ref{cor:fss-factor} applies to its entire closed ideal.
\end{proof}

Now we can come to the proof of Theorem~\ref{th:endpoint-counts}.

\begin{proof}[Proof of Theorem~\ref{th:endpoint-counts}]
	The proof is divided into three steps.

\noindent{\bf Step 1.} We count the ideals on \(X_1=L_1[0,1]\).
Acuaviva \cite{A} first announced a construction of
\(2^{\cc}\) closed ideals in \(\B(X_1)\).
Our Theorem~\ref{main}\eqref{part:e} gives  the same count within an antichain of pairwise nonisomorphic ideals consisting entirely of finitely strictly singular operators.
By Corollary~\ref{distance}, each \(T_\alpha\) has distance one
from the ideal generated by the other Walsh operators in the family.
Thus the \(\cc\) closed principal ideals \(\ideal{T_\alpha}\) are distinct.

\noindent{\bf Step 2.} Let \(Y=C[0,1]\) and take the same almost disjoint
family \(\Gamma\). For each \(\alpha\in\Gamma\), a finite union of other
members meets \(\alpha\) in only finitely many points. Proposition~\ref{prop:continuousdistance}
therefore puts \(K_\alpha\) at distance one from the closed ideal generated by
all \(K_\beta\) with \(\beta\ne\alpha\). This also distinguishes the
\(\cc\) principal ideals \(\ideal{K_\alpha}\).

To count isomorphism types, write \(K_\alpha=iD_\alpha W\).
The coordinate projections \(D_\alpha\) on \(c_0(\Sigma)\), the embedding
\(i\) and the Walsh coefficient map \(W\) give the factorization in
Corollary~\ref{blockcriterion}, and the distance estimate verifies
\eqref{eq:separated}. The corollary gives an antichain of \(2^\cc\)
nonzero proper ideals that are pairwise nonisomorphic as Banach spaces.
Each generator factors through the inclusion \(u_\Sigma:\ell_2(\Sigma)\to c_0(\Sigma)\),
so every operator in these ideals is finitely strictly singular by
Corollary~\ref{cor:fss-factor}.

For \(E=L_1[0,1]\) or \(E=C[0,1]\), a bounded operator on \(E\) is
determined by its values on a countable dense set. Thus
\(|\B(E)|\le\cc^{\aleph_0}=\cc\), whence \(P(E)\le\cc\) and
\(N(E)\le2^\cc\). In particular, the number of Banach-space isomorphism
types of closed ideals of \(\B(Y)\) is at most \(N(Y)\le2^\cc\).
The antichain above attains this bound.

\noindent{\bf Step 3.} We count the ideals on \(L_\infty[0,1]\) using
the generators on \(X=\ell_\infty\). For \(\Gamma\subseteq\omega^*\) put
\(\mathcal J_\Gamma=\ideal{\{S_{\mathfrak u}:{\mathfrak u}\in\Gamma\}}\).
If \({\mathfrak u}\in\Gamma\setminus\Gamma'\), Theorem~\ref{inf:separation} gives
\(S_{\mathfrak u}\in\mathcal J_\Gamma\) and \(\dist(S_{\mathfrak u},\mathcal J_{\Gamma'})=1\).
Thus \(\Gamma\mapsto\mathcal J_\Gamma\) embeds
\((\mathcal P(\omega^*),\subseteq)\) into the closed ideals contained
in \(\ideal{H}\).

To see that \(|\omega^*|=2^\cc\), take the countable set of pairs
\((n,u)\) with \(u:2^n\to\{0,1\}\). The sets
\(A_x=\{(n,u):u(x|n)=1\}\), \(x\in2^\omega\), form an independent
family. Every finite pattern occurs at arbitrarily large \(n\), since
distinct branches eventually have distinct prefixes. Each choice of signs
on the family therefore extends, together with the cofinite filter, to a
free ultrafilter. Different choices give different ultrafilters, and
the upper bound follows by counting families of subsets of \(\omega\).

Counting all subfamilies, and then singletons, gives
\[
 2^{2^\cc}=|\mathcal P(\omega^*)|\le N(X)\le2^{|\B(X)|},
 \qquad 2^\cc=|\omega^*|\le P(X)\le|\B(X)|.
\]
A bounded sequence of scalars is determined by countably many
coordinates, and the constant sequences already have cardinality
\(\cc\). Thus \(|X|=\cc\), and \(|\B(X)|\le\cc^\cc=2^\cc\), so both lower
bounds are attained. All the ideals \(\mathcal J_\Gamma\) consist of
finitely strictly singular operators by Theorem~\ref{inf:separation}.
On \(X_\infty=L_\infty[0,1]\), Corollary~\ref{inf:lebesgue-transfer}
gives the same order embedding using the ideals generated by subfamilies
of the lifts. In particular the \(2^\cc\) singleton families give
different principal ideals. Lebesgue measure on \([0,1]\) is finite, so
\(X_\infty\) injects into \(L_1[0,1]\) by the natural inclusion.
The constant functions give the reverse cardinal bound, hence
\(|X_\infty|=\cc\) and the same upper bounds apply.
\end{proof}

\bigskip

\section{Large ideals on \texorpdfstring{$L_1[0,1]$}{L1[0,1]}}\label{sec:large-endpoint}

We identify \(X_1\) with \(X=L_1(\T,m)\) via \([0,1)\), where \(m\) is normalized Haar measure on \(\T=\R/\Z\). Over either scalar field, positivity means that real nonnegative functions have real nonnegative images.
Since \(\D\) is a closed two-sided ideal, so is each closed power \(\I_n\), and combining adjacent factors gives \(\I_{n+1}\subseteq\I_n\).
Nasseri computed the distance to \(\I_2\) for a class of convolution operators on complex \(L_1\) \cite[Theorem~1.2]{N}. We construct a single convolution operator \(R\) and, for each \(n\), a test that vanishes on \(\I_{n+1}\) and detects \(R^n\).

\subsection{Path measures and translates of sumsets}
Write \(M(\T)\) for the finite scalar Borel measures with the total variation norm, and \(h_\#\rho(A)=\rho(h^{-1}(A))\) for pushforward. Each \(T\in\B(X)\) has a measure-valued input kernel \(\alpha_y^T(dx)\), where \(y\) is the input and \(x\) the output. It satisfies
\begin{equation}\label{eq:kernel}
 \int_A T\ind_B\,dm=\int_B\alpha_y^T(A)\,dm(y)
 \qquad(A,B\subseteq\T\ {\rm Borel}).
\end{equation}
Here is a construction over either scalar field, following the positive case in \cite[Section~4]{N}.
Take a countable dense subspace of \(C(\T)\) over \(\mathbb Q\) or \(\mathbb Q+i\mathbb Q\), as appropriate, whose nonnegative members are dense in the positive cone. Choose Borel representatives of \(T^*u\) on this subspace. Outside a common Borel null set, \(u\mapsto(T^*u)(y)\) is linear over the chosen field, is bounded by \(\|T\|\|u\|_\infty\), and is positive if \(T\ge0\).
By continuity and the Riesz representation theorem it extends to integration against a measure \(\alpha_y^T\) with \(\|\alpha_y^T\|\le\|T\|\), positive if \(T\ge0\). Set \(\alpha_y^T=0\) on the exceptional set.
For continuous \(u\), uniform approximation shows that \(y\mapsto\int u\,d\alpha_y^T\) is a Borel representative of \(T^*u\) under our bilinear pairing. Consequently, for every \(f\in L_1(m)\),
\[
 \int u\,Tf\,dm=\int f(y)\left(\int u(x)\,d\alpha_y^T(x)\right)dm(y).
\]
Bounded convergence and the functional monotone class theorem extend measurability and this identity to bounded Borel \(u\). Taking \(u=\ind_A\) and \(f=\ind_B\) gives \eqref{eq:kernel}. Agreement on a countable dense set of continuous tests gives uniqueness as measures outside a common \(m\)-null set.

Nasseri \cite[Lemma~4.1]{N} proved that the input kernel of a positive Dunford--Pettis operator on complex \(L_1\) is atomless almost everywhere. In the induction below the output variable is transformed by a Borel map \(h\), so we need atomlessness after pushforward by \(h\).

\begin{lem}\label{l:diffuse}
Let \(T\) be a positive Dunford--Pettis operator on \(X\), and let \(h:\T\to\T\) be a Borel map such that \(h_\#m\) is atomless. Then \(h_\#\alpha_y^T\) is atomless for \(m\)-almost every \(y\).
\end{lem}
\begin{proof}
Put \(\eta=h_\#m\). By the isomorphism theorem for standard atomless probability spaces \cite[Theorem~17.41]{K}, there is a Borel map
\(\phi:\T\to\T\) with \(\phi_\#\eta=m\). Set \(\psi=\phi\circ h\), so \(\psi_\#m=m\). For \(f\in X\) define
\[
   V_\psi f=\frac{d\,\psi_\#(fm)}{dm}.
\]
The density exists since \(\psi_\#(fm)\ll\psi_\#m=m\). Pushforward decreases total variation, so \(V_\psi\) is a positive linear contraction. In particular \(V_\psi T\) is positive and Dunford--Pettis. For Borel sets \(A,B\), the kernel identity gives
\[
 \int_A V_\psi T\ind_B\,dm
 =\int_{\psi^{-1}(A)}T\ind_B\,dm
 =\int_B(\psi_\#\alpha_y^T)(A)\,dm(y).
\]
By uniqueness of the kernel, \(\psi_\#\alpha_y^T\) is the input kernel of \(V_\psi T\) almost everywhere. Nasseri's atomlessness lemma \cite[Lemma~4.1]{N} applies to this composition. For real scalars, apply it to the positive complexification of \(V_\psi T\). This operator is Dunford--Pettis since the real and imaginary parts of
a weakly null sequence are weakly null over the reals. The same kernel represents the complexification by linearity on the two parts. Thus \(\psi_\#\alpha_y^T\) is atomless almost everywhere. If the positive measure \(h_\#\alpha_y^T\) had an atom at \(t\), its pushforward by \(\phi\) would have an atom at \(\phi(t)\).
\end{proof}

We now associate a measure on the circle to each \(T\in\B(X)\). Define
\[
 \Gamma_T(dx,dy)=\alpha_y^T(dx)\,m(dy),\qquad
 \sigma(T)=d_\#\Gamma_T,\qquad d(x,y)=x-y .
\]
For a Borel set \(E\subseteq\T^2\), the function \(y\mapsto\int\ind_E(x,y)\,d\alpha_y^T(x)\) is Borel by a monotone class argument starting with rectangles. The uniform variation bound gives countable additivity of \(\Gamma_T\) and \(\|\sigma(T)\|\le\|\Gamma_T\|\le\|T\|\). Identity \eqref{eq:kernel} on rectangles gives linearity in \(T\) over the chosen scalar field.
For positive operators this is the displacement formula for Nasseri's translation-averaged symbol \cite[Proposition~2.3 and Lemma~4.2]{N}. For a convolution operator \(C_\rho f(x)=\int f(x-s)\,d\rho(s)\), the kernel is \(\delta_y*\rho\), so \(\sigma(C_\rho)=\rho\).

For positive operators \(T_1,\ldots,T_r\in\B(X)\), start with \(m(dx_r)\) and apply their kernels from right to left to obtain the finite path measure
\begin{equation}\label{eq:path}
 d\Pi=\alpha^{T_1}_{x_1}(dx_0)\alpha^{T_2}_{x_2}(dx_1)
           \cdots\alpha^{T_r}_{x_r}(dx_{r-1})\,dm(x_r).
\end{equation}
Each kernel sends a measure with density \(f\ge0\) in \(L_1(m)\) to the measure with density \(T_j f\), by \eqref{eq:kernel} and approximation by simple functions. Starting with \(\ind_B\,m\) at \(x_r\) therefore gives
\[
 \Pi\{x_0\in A,\ x_r\in B\}
 =\int_A T_1\cdots T_r\ind_B\,dm
 =\Gamma_{T_1\cdots T_r}(A\times B).
\]
Thus \(\Gamma_{T_1\cdots T_r}\) is the endpoint marginal of \(\Pi\). For the tail path formed by \(T_{j+1},\ldots,T_r\), the same calculation starting with \(m\) gives the \(x_j\)-marginal \((T_{j+1}\cdots T_r\ind)\,m\), with marginal \(m\) for \(j=r\). This absolute continuity allows an input kernel to be changed on an \(m\)-null set without affecting the path measure.

Varopoulos \cite{V} constructed perfect strongly independent sets supporting nonzero Rajchman measures. Ghandehari \cite[preprint, Lemma~2.7]{G} deduced the compact, positive version for nondiscrete metrizable locally compact abelian groups. Applying it to \(\T\) and normalizing the measure gives a compact perfect strongly
independent set \(P\subset\T\) supporting a Rajchman probability \(\mu\). In the convention of \cite[preprint, Definition~2.5]{G}, \(k(P)\) is the least positive integer annihilating all of \(P\), or \(\infty\) if there is none. Each map \(t\mapsto kt\) for \(k\ge1\) has finite kernel on \(\T\), whereas \(P\) is infinite. Hence \(k(P)=\infty\). In this case, the definition says that any relation \(\sum_{j=1}^d n_jp_j=0\) with distinct \(p_j\in P\) and \(n_j\in\Z\) forces every \(n_j=0\). In particular, \(P\) is independent over \(\Z\). Put
\[
 S_0=\{0\},\qquad S_k=\underbrace{P+\cdots+P}_{k},\qquad
 G_P=\langle P\rangle_\Z=\bigcup_{i,j\ge0}(S_i-S_j).
\]
We apply to \(G_P\) the torsion-coset argument for sumsets in \cite[Lemma~5.2]{N}. As a countable union of compact sets, \(G_P\) is Borel. It is free abelian, so \(G_P\cap(\mathbb Q/\Z)=\{0\}\). The infinitely many cosets
\(t+G_P\), \(t\in\mathbb Q/\Z\), are disjoint and each has measure \(m(G_P)\). Hence \(m(G_P)=0\). For a Borel map \(h:\T\to\T\), consider the condition
\begin{equation}\label{eq:coset}
                m\big(h^{-1}(a+G_P)\big)=0\quad\hbox{for every }a\in\T .
\end{equation}
Haar invariance gives \eqref{eq:coset} for \(h=\Id_\T\). For any \(h\) satisfying it, \(h_\#m\) is atomless since each singleton lies in a coset of \(G_P\).

To see why the cosets appear, take the positive rank-one
operators \(T_1=T_2:f\mapsto(\int f\,dm)\ind\). The path measure in \eqref{eq:path} is then \(m^{\otimes3}\). The Rajchman probability \(\mu\) is atomless \cite[Lemma~2.1]{N}. Choose a Borel map \(h\) carrying \(m\) to \(\mu\), and take \(g=0\). Although \(h_\#m\) is atomless, we have
\[
 \Pi\{h(x_0)-g(x_2)\in P\}=\mu(P)=1,\qquad
 m(h^{-1}(G_P))=\mu(G_P)=1 .
\]
Thus atomlessness by itself would already permit positive mass on \(S_1\) for a path of two Dunford--Pettis operators.

\Needspace{8\baselineskip}
We next compare two translates of sumsets. Cancelling common summands explains why sets of lower degree enter the path argument.

\begin{lem}\label{l:overlap}
Let \(b,t\in\T\) and let \(k,n\) be integers with \(1\le k\le n\).
If \(b-t\notin S_{n-k}\), then \((b+S_k)\cap(t+S_n)\) is empty or is contained in a translate of \(S_j\) for some \(0\le j<k\). When \(k=n\), this conclusion holds for every \(b\ne t\).
\end{lem}
\begin{proof}
Suppose that the intersection is nonempty, and write \(b+u=t+v\) with \(u\in S_k\) and \(v\in S_n\). Cancel common summands in \(v-u=b-t\). Since \(G_P\) is free on \(P\), the remaining positive and negative multisets \(B,A\) are determined by \(b-t\), and \(|B|-|A|=n-k\). If \(A=\varnothing\), then \(b-t\in S_{n-k}\). Otherwise the representation of every such \(u\) contains \(A\), so
\[
 (b+S_k)\cap(t+S_n)\subseteq b+\sum_{p\in A}p+S_{k-|A|},
 \qquad 0\le k-|A|<k .
\]
The sum counts multiplicities. For \(k=n\), \(S_{n-k}=\{0\}\).
\end{proof}

When a kernel gives positive mass to a translate of \(S_n\), we need to detect this using countably many Borel choices. The overlap estimate lets us make these choices one degree at a time.

\begin{lem}\label{l:labels}
Let \((\rho_z)_{z\in\T}\) be a Borel kernel of finite positive atomless measures on \(\T\). For each positive integer \(n\), there are Borel sets \(D_{ki}\subseteq\T\) and Borel maps \(b_{ki}:D_{ki}\to\T\), indexed by \(1\le k\le n\) and \(i\in\N\), with the following properties.
\begin{enumerate}
\item For each \(k,i\) and every \(z\in D_{ki}\), one has
\(\rho_z(b_{ki}(z)+S_k)>0\).
\item For every \(z,t\in\T\) with \(\rho_z(t+S_n)>0\), there are indices
\(k,i\) such that \(z\in D_{ki}\) and \(b_{ki}(z)-t\in S_{n-k}\).
\end{enumerate}
Moreover, if \(\int\rho_z\,dm(z)\) assigns zero mass to every coset of \(G_P\), then each \(b_{ki}\), extended by the identity outside \(D_{ki}\), satisfies \eqref{eq:coset}.
\end{lem}
\begin{proof}
Set \(\rho_z^{(0)}=\rho_z\). Suppose that \(\rho_z^{(k-1)}\) gives zero mass to every translate of \(S_j\) for \(0\le j<k\). For \(k=1\), this follows from atomlessness. Define
\[
      B_k=\{(z,b):\rho_z^{(k-1)}(b+S_k)>0\}.
\]
The map \((z,b)\mapsto\rho_z^{(k-1)}(b+S_k)\) is Borel, since it is the integral of \(\ind_{S_k}(x-b)\) against a Borel kernel. Hence \(B_k\) is Borel. For fixed \(z\), Lemma~\ref{l:overlap} and the induction hypothesis show that the translates indexed by \(B_k(z)\) have pairwise \(\rho_z^{(k-1)}\)-null intersections. Hence, for every finite subset \(F\subseteq B_k(z)\),
\[
   \sum_{b\in F}\rho_z^{(k-1)}(b+S_k)\le \rho_z^{(k-1)}(\T).
\]
For \(j\ge1\), let \(F_j=\{b:\rho_z^{(k-1)}(b+S_k)\ge1/j\}\). Then \(|F_j|\le j\rho_z^{(k-1)}(\T)\) and \(B_k(z)=\bigcup_{j\ge1}F_j\) is countable.

By the Lusin--Novikov theorem \cite[Theorem~18.10]{K}, \(B_k\) is a countable union of graphs of partial Borel maps \(b_{ki}\). Set
\[
 U_k(z)=\bigcup_{i:z\in D_{ki}}(b_{ki}(z)+S_k),\qquad
 \rho_z^{(k)}=\ind_{\T\setminus U_k(z)}\,\rho_z^{(k-1)} .
\]
The set \(\{(z,x):x\in U_k(z)\}\) is Borel, so \(\rho^{(k)}\) is
a Borel kernel. Each translate of \(S_k\) of positive residual mass lies in \(U_k(z)\). Thus \(\rho_z^{(k)}\) vanishes on translates of \(S_j\) for \(0\le j\le k\).

Fix \(z,t\), and put \(F=t+S_n\). Since \(\rho_z^{(n)}(F)=0\),
telescoping gives
\[
 \rho_z(F)=\sum_{k=1}^n \rho_z^{(k-1)}\bigl(F\cap U_k(z)\bigr).
\]
If \(\rho_z(F)>0\), there exist indices \(k,i\) such that \(z\in D_{ki}\) and
\[
 \rho_z^{(k-1)}\big(F\cap(b_{ki}(z)+S_k)\big)>0 .
\]
As \(\rho_z^{(k-1)}\) vanishes on every translate of \(S_j\) for \(j<k\), Lemma~\ref{l:overlap} gives \(b_{ki}(z)-t\in S_{n-k}\), proving (2). For (1), \((z,b_{ki}(z))\in B_k\) gives
\(\rho_z(b_{ki}(z)+S_k)\ge\rho_z^{(k-1)}(b_{ki}(z)+S_k)>0\).

Fix \(a\in\T\) and put \(D'=D_{ki}\cap b_{ki}^{-1}(a+G_P)\). Since \(S_k\subset G_P\),
\[
  0\le \int_{D'}\rho_z(b_{ki}(z)+S_k)\,dm(z)
     \le \int_{\T}\rho_z(a+G_P)\,dm(z)=0 .
\]
By (1), the integrand is strictly positive on \(D'\), so \(m(D')=0\). For the extension \(\widetilde b_{ki}\), by the identity, we have
\[
 \widetilde b_{ki}^{-1}(a+G_P)
     =D'\,\cup\,\bigl(D_{ki}^{\,c}\cap(a+G_P)\bigr).
\]
Both sets on the right are \(m\)-null, proving \eqref{eq:coset}.
\end{proof}

\subsection{A vanishing criterion and the successive quotients}
Consider first a path of three positive Dunford--Pettis operators and the sumset \(S_2=P+P\). Let \(h,g:\T\to\T\) be Borel maps, with \(h\) satisfying \eqref{eq:coset}. For fixed \(x_1,x_3\), integrating the indicator of \(\{h(x_0)-g(x_3)\in S_2\}\) in \(x_0\) gives \(\rho_{x_1}(g(x_3)+S_2)\), where
\(\rho_z=h_\#\alpha_z^{T_1}\). After the null-set modification justified below, Lemma~\ref{l:labels} shows that positive mass requires, for some \(i\), one of the two relations
\[
 \widetilde b_{1i}(x_1)-g(x_3)\in P,\qquad
 \widetilde b_{2i}(x_1)=g(x_3).
\]
These are events for the path of \(T_2,T_3\), of degrees \(1\) and \(0\), respectively. Each new first map \(\widetilde b_{ki}\) satisfies \eqref{eq:coset}. This is why the induction below treats all such maps at once, even though the final test uses only \(h=g=\Id_\T\).

\begin{thm}\label{t:path}
Let \(r,n\) be integers with \(0\le n<r\). Let \(T_1,\ldots,T_r\)
be positive Dunford--Pettis operators on \(X\) with path measure \(\Pi\) as in \eqref{eq:path}. For every pair of Borel maps \(h,g:\T\to\T\) such that \(h\) satisfies \eqref{eq:coset},
\begin{equation}\label{eq:van}
       \Pi\{h(x_0)-g(x_r)\in S_n\}=0 .
\end{equation}
\end{thm}
\begin{proof}
We induct on \(r\), simultaneously for all \(n<r\) and all admissible \(h,g\). The proof is divided into three steps.

\noindent{\bf Step 1.} We choose an atomless version of the kernel \(\rho_z=h_\#\alpha_z^{T_1}\). By \eqref{eq:coset}, \(h_\#m\) is atomless. Lemma~\ref{l:diffuse} then implies that \(\rho_z\) is atomless for \(m\)-almost every \(z\). Let \(\mathcal P_j\) be the partition of \([0,1)\cong\T\) into half-open
dyadic intervals of length \(2^{-j}\), and let \(\Delta\) denote the diagonal in \(\T^2\). For each \(z\), continuity from above gives
\[
 a(z):=(\rho_z\otimes\rho_z)(\Delta)
     =\lim_{j\to\infty}\sum_{I\in\mathcal P_j}\rho_z(I)^2,
\]
since the unions of the squares \(I\times I\) decrease to \(\Delta\). Thus \(a\) is Borel, and \(N=\{z:a(z)>0\}\) is exactly the null set where \(\rho_z\) has an atom. Replace \(\rho_z\) by zero on \(N\). The \(x_1\)-marginal for \(T_2,\ldots,T_r\) is \((T_2\cdots T_r\ind)m\), including \(m\) when \(r=1\), so it gives \(N\) zero mass. By \eqref{eq:kernel},
\[
 \int \rho_z\,dm(z)=h_\#((T_1\ind)m)\ll h_\#m,\qquad
 \int \rho_z(a+G_P)\,dm(z)=0\quad(a\in\T).
\]

\noindent{\bf Step 2.} We prove \eqref{eq:van} for \(n=0\).
Let \(\Pi'\) denote the path measure of \(T_2,\ldots,T_r\), with \(\Pi'=m\) for \(r=1\). When \(n=0\), atomlessness gives
\[
 \Pi\{h(x_0)=g(x_r)\}
 =\int\rho_{x_1}(\{g(x_r)\})\,d\Pi'=0 .
\]
This includes the base case \(r=1\).

\noindent{\bf Step 3.} We reduce positive degrees to paths with one fewer factor. Fix \(1\le n<r\) and assume \eqref{eq:van} for \(r-1\) factors at every degree \(0\le j<r-1\). Integration in \(x_0\) gives
\[
 \Pi\{h(x_0)-g(x_r)\in S_n\}
 =\int \rho_{x_1}\big(g(x_r)+S_n\big)\,d\Pi' .
\]
By Lemma~\ref{l:labels}, the integrand can be positive only on
\[
 \bigcup_{k=1}^n\bigcup_{i\in\N}
 \{x_1\in D_{ki},\ \widetilde b_{ki}(x_1)-g(x_r)\in S_{n-k}\},
\]
where \(\widetilde b_{ki}\) is the extension by the identity and satisfies \eqref{eq:coset} by Lemma~\ref{l:labels}. Since \(0\le n-k<r-1\), each event is \(\Pi'\)-null by induction. Countable subadditivity gives \eqref{eq:van}.
\end{proof}

Taking \(h=g=\Id_\T\) in Theorem~\ref{t:path} gives the endpoint difference that defines the symbol \(\sigma\). We pass from vanishing for products of positive operators in \(\D\) to a test on the whole closed ideal \(\I_{n+1}\).

\begin{lem}\label{l:symbol-test}
For every \(n\ge1\), the contraction \(L_n:T\mapsto\sigma(T)|_{S_n}\) annihilates \(\I_{n+1}\).
\end{lem}
\begin{proof}
For \(r>n\) and positive Dunford--Pettis factors, take
\(h=g=\Id_\T\) in Theorem~\ref{t:path}. By the endpoint marginal of \eqref{eq:path}, for every Borel \(B\subseteq S_n\),
\[
 0\le \sigma(T_1\cdots T_r)(B)
 =\Pi\{x_0-x_r\in B\}
 \le\Pi\{x_0-x_r\in S_n\}=0 .
\]
Hence \(L_n(T_1\cdots T_r)=0\) as a measure. On real \(L_1\), the Dunford--Pettis operators form a solid sublattice by Bourgain's theorem \cite{BourgainDP}. Liu
\cite[Lemma~2.17]{L} proved the stronger band property. In
particular, \(T\in\D\) has the lattice decomposition
\(T=T^+-T^-\) with \(T^\pm\) positive and in \(\D\). For complex \(T\in\D\), let \(A\) and \(B\) be the real and
imaginary parts of the restriction of \(T\) to real-valued functions. Both are Dunford--Pettis, since a real weakly null sequence remains weakly null in the complexification. Applying the real decomposition gives
\[
 T=(A^+)^{\mathbb C}-(A^-)^{\mathbb C}
      +i(B^+)^{\mathbb C}-i(B^-)^{\mathbb C}.
\]
Each positive real summand \(U\) remains positive and Dunford--Pettis after complexification. Indeed, \(f_j=u_j+iv_j\rightharpoonup0\) implies \(u_j,v_j\rightharpoonup0\) in real \(L_1\) by extension of
real functionals, and
\[
 \|U^{\mathbb C} f_j\|_1\le \|Uu_j\|_1+\|Uv_j\|_1\longrightarrow0.
\]
By multilinearity, \(L_n\) vanishes on all products of \(n+1\) factors in \(\D\). Passing to their closed linear span gives
\begin{equation}\label{eq:symbol}
        \sigma(W)|_{S_n}=0\qquad(W\in\I_{n+1},\ n\ge1).
\end{equation}
\end{proof}

For \(\rho\in M(\T)\), write \(\widehat\rho(j)=\int_\T e^{-2\pi i jx}\,d\rho(x)\). The Rajchman condition is \(\widehat\rho(j)\to0\) as \(|j|\to\infty\). We use these complex Fourier coefficients also for real signed measures, whose convolution operators preserve real-valued functions.
Nasseri \cite[Lemma~2.2]{N} proves the convolution criterion for complex measures. For the convolution operators used below, we need the implication from Fourier decay to the Dunford--Pettis property over either scalar field.

\begin{lem}\label{l:rajchman-dp}
If \(\rho\) is a finite scalar Rajchman measure, convolution by \(\rho\) is Dunford--Pettis on \(L_1(\T,m)\).
\end{lem}
\begin{proof}
Fix a weakly compact \(K\subset L_1(m)\) and put \(f_M=f\ind_{\{|f|\le M\}}\). Let \(P_N\) be the Fourier projection in complex \(L_2(m)\) onto the frequencies \(|j|\le N\). This projection preserves real-valued functions
because the frequency set is symmetric. Since \(m(\T)=1\), Plancherel's identity gives
\begin{align*}
 \|C_\rho f-P_N C_\rho f_M\|_1
 &\le \|\rho\|\int_{\{|f|>M\}}|f|\,dm+\|(I-P_N)C_\rho f_M\|_2\\
 &\le \|\rho\|\int_{\{|f|>M\}}|f|\,dm
       +M\sup_{|j|>N}|\widehat\rho(j)|.
\end{align*}
Uniform integrability of \(K\) and the Rajchman property give
\[
 \lim_{M\to\infty}\limsup_{N\to\infty}\sup_{f\in K}
 \|C_\rho f-P_N C_\rho f_M\|_1=0 .
\]
For fixed \(M,N\), the approximants form a bounded set in a
finite-dimensional space. Thus \(C_\rho(K)\) is relatively norm compact, and weak continuity gives \(\|C_\rho f_j\|_1\to0\) whenever \(f_j\rightharpoonup0\).
\end{proof}

\Needspace{5\baselineskip}
By \eqref{eq:symbol}, \(\sigma(T)|_{S_n}\) depends only on
\(T+\I_{n+1}\). Its absolutely continuous part with respect to
\(\mu^{*n}\) will recover the function embedded in the quotient.

\begin{cor}\label{c:quotient}
For every \(n\ge1\), the quotient \(\I_n/\I_{n+1}\) contains a contractively complemented isometric copy of \(L_1[0,1]\).
\end{cor}
\begin{proof}
Fix \(n\) and put \(\nu=\mu^{*n}\). We divide the proof into three steps.

\noindent{\bf Step 1.} We show that \(C_{b\mu}\in\D\) for every \(b\in L_1(\mu)\). We use the absolute-continuity property of Rajchman measures \cite[Lemma~2.1]{N} in the following elementary form. For \(b\in L_1(\mu)\) and a trigonometric polynomial
\(p=\sum_k c_k e^{2\pi i k(\cdot)}\),
\[
 |\widehat{b\mu}(j)-\widehat{p\mu}(j)|\le\|b-p\|_{L_1(\mu)},
 \qquad \widehat{p\mu}(j)=\sum_k c_k\widehat\mu(j-k)\longrightarrow0 .
\]
Stone--Weierstrass gives uniform density of trigonometric polynomials in \(C(\T)\), and regularity of \(\mu\) gives density of \(C(\T)\) in \(L_1(\mu)\). For real \(b\), taking real parts of the approximants gives real trigonometric polynomials with the same approximation bound. Hence \(b\mu\) is Rajchman. Lemma~\ref{l:rajchman-dp} gives \(C_{b\mu}\in\D\).

\noindent{\bf Step 2.} We show that \(C_{f\nu}\in\I_n\) for every \(f\in L_1(\nu)\). Let \(s(p_1,\ldots,p_n)=\sum_j p_j\). Since \(s_\#\mu^{\otimes n}=\nu\), each \(f\in L_1(\nu)\) satisfies \(f\nu=s_\#((f\circ s)\mu^{\otimes n})\). Approximate \(f\circ s\) in \(L_1(\mu^{\otimes n})\) by finite sums of products of bounded one-variable functions over the given scalar field. Rectangle indicators have this form, and their linear span is dense by the monotone class theorem for the finite product measure. For a product of such functions,
\[
 s_\#\!\left(\prod_{j=1}^n b_j(p_j)\,\mu^{\otimes n}\right)
   =(b_1\mu)*\cdots*(b_n\mu),\qquad
 C_{(b_1\mu)*\cdots*(b_n\mu)}=C_{b_1\mu}\cdots C_{b_n\mu}.
\]
Pushforward is contractive in the total variation norm, and
\(\|C_\rho\|\le\|\rho\|\). Passing to the limit gives \(C_{f\nu}\in\I_n\).

\noindent{\bf Step 3.} We construct the isometric embedding and a contractive projection onto its range. Define maps between \(L_1(\nu)\) and \(\I_n/\I_{n+1}\) by
\[
 U f=[C_{f\nu}],\qquad V[T]=\frac{d(\sigma(T)|_{S_n})_{\mathrm{ac},\nu}}{d\nu},
\]
where the subscript denotes the absolutely continuous part relative to \(\nu\). Uniqueness of the Lebesgue decomposition makes this operation linear over the given field. Its norm is at most one because the variations of the two mutually singular parts add. By \eqref{eq:symbol}, \(V\) is well defined and
\[
 \|V[T]\|_1\le\inf_{W\in\I_{n+1}}\|\sigma(T-W)|_{S_n}\|
 \le\|[T]\|,
 \qquad \|Uf\|\le\|C_{f\nu}\|\le\|f\|_1 .
\]
Since \(\sigma(C_{f\nu})=f\nu\) and \(\nu(S_n)=1\), we have \(VU=\Id\). It follows that
\[
 \|f\|_1=\|VUf\|_1\le\|Uf\|\le\|f\|_1,\qquad
 (UV)^2=UV,\qquad \operatorname{ran}(UV)=U(L_1(\nu)).
\]
Thus \(U\) is an isometry and \(UV\) is a contractive projection onto its range.

For \(n=1\), \(\nu=\mu\) is atomless by the Rajchman property \cite[Lemma~2.1]{N}. For \(n\ge2\), \(\nu(\{t\})=\int\mu(\{t-s\})\,d\mu^{*(n-1)}(s)=0\) for every \(t\). The isomorphism theorem for standard atomless probability spaces \cite[Theorem~17.41]{K} therefore identifies \(L_1(\nu)\) isometrically with \(L_1[0,1]\).
\end{proof}

We apply the symbol test to the convolution powers of \(\mu\). To show that the resulting ideals are large, we exhibit a projection that belongs to every closed power of \(\D\).

\begin{proof}[Proof of Theorem~\ref{t:main}]
	We divide the proof into three steps.
	
\noindent{\bf Step 1.} We separate \(R^n\) from \(\I_{n+1}\) for every \(n\). Let \(R=C_\mu\) for the Rajchman probability measure \(\mu\) on \(P\). Then \(R\) is a positive contraction in \(\D\) by Lemma~\ref{l:rajchman-dp}.
For \(n\ge1\), \(R^n=C_{\mu^{*n}}\in\I_n\). Since \(\mu^{*n}\) is a probability measure supported on \(S_n\),
\[
 R^n\ind=\ind,\qquad \|R^n\|=1,\qquad \mu^{*n}(S_n)=1 .
\]
For every \(W\in\I_{n+1}\), \eqref{eq:symbol} gives
\[
 1=\|\mu^{*n}\|=\|\sigma(R^n-W)|_{S_n}\|\le\|R^n-W\| .
\]
Since \(\|R^n\|=1\), this yields \(\dist(R^n,\I_{n+1})=1\) and
\(\I_{n+1}\subsetneq\I_n\).

The bound \(n<r\) in Theorem~\ref{t:path} is sharp. Taking
\(r=n\ge1\), \(T_j=R\) for \(1\le j\le n\), and \(h=g=\Id_\T\) gives
\[
 \Pi\{x_0-x_n\in S_n\}=\sigma(R^n)(S_n)=\mu^{*n}(S_n)=1 .
\]

\noindent {\bf Step 2.} We prove that every \(\I_n\) is large using the complemented \(\ell_1\) argument from the proof of \cite[Corollary~1.3]{N}. Let \(E\) be conditional expectation onto the \(\sigma\)-algebra of a countably infinite measurable partition \((A_k)\) of \(\T\) into sets of
positive measure. Define \(j:\ell_1\to X\) and \(q:X\to\ell_1\) by
\[
      je_k=m(A_k)^{-1}\ind_{A_k},\qquad
      qf=\Big(\int_{A_k} f\,dm\Big)_{k\ge1}.
\]
Disjointness makes \(j\) an isometry, and \(q\) is a contraction with \(qj=\Id_{\ell_1}\) and \(jq=E\). For a weakly null sequence \((f_i)\) in \(X\), the sequence \((qf_i)\) is weakly null in \(\ell_1\) and therefore norm null by Schur's theorem. This proves \(E\in\D\). Consequently
\[
 E^n=E\in\I_n,\qquad E|_{\operatorname{ran}E}=\Id_{\operatorname{ran}E},
\]
and each \(\I_n\) is large.

\noindent{\bf Step 3.} We prove that every \(\I_n\) is proper.
Take the Rademacher functions on \([0,1]\). For every \(g\in L_\infty[0,1]\), Bessel's inequality gives
\[
 \sum_j\left|\int_0^1g(t)r_j(t)\,dt\right|^2\le\|g\|_2^2 .
\]
Thus \(r_j\rightharpoonup0\) in \(X_1\) and \(\|r_j\|_1=1\), so
\(\Id_{X_1}\notin\D\) and \(\I_n\subseteq\D\subsetneq\B(X_1)\).
\end{proof}

On complex \(L_1\), Nasseri identified the closed square of \(\D/\mathcal G\) with \(\I_2/\mathcal G\) \cite[Corollary~5.3]{N}. The projection onto a copy of \(\ell_1\) used above generates \(\mathcal G\) and belongs to every \(\I_n\). We use it to identify all the closed powers in the quotient and compute the distance from the image of \(R^n\) to the next power.

\begin{cor}\label{cor:representable-powers}
Over either scalar field, let \(\mathcal G\) be the ideal of representable operators and let \(\pi:\B(X)\to\B(X)/\mathcal G\) be the quotient map. For every integer \(n\ge1\), the \(n\)th closed power of \(\D/\mathcal G\) is \(\pi(\I_n)\), and \(\dist(\pi(R^n),\pi(\I_{n+1}))=1\).
\end{cor}
\begin{proof}
On complex \(L_1\) the representable operators form a closed ideal. The Lewis--Stegall theorem \cite{LS}, in the formulation of Choi \cite[Section~3, Theorem~3.1]{Choi}, identifies them as exactly the operators \(T=AB\) with \(B:X\to\ell_1\) and \(A:\ell_1\to X\) bounded.

For real \(X\), write \(T^{\mathbb C}(u+iv)=Tu+iTv\). A real Bochner kernel for \(T\) also represents \(T^{\mathbb C}\).
Conversely, the real part of a Bochner kernel for \(T^{\mathbb C}\) represents \(T\) on real inputs. Thus the real representable operators form a closed ideal as well: complexification respects products and \(\|T^{\mathbb C}\|\le2\|T\|\). A real factorization through \(\ell_1\) complexifies. Conversely, if \(T^{\mathbb C}=AB\) factors through complex \(\ell_1\), restrict \(B\) to real inputs and take the real part of the output of \(A\). These real-linear maps factor \(T\) through complex \(\ell_1\) regarded as a real space, which is isomorphic to real \(\ell_1\) by interlacing the real and imaginary coordinates. Thus the same characterization holds on real \(X\).

In either case, the conditional expectation \(E=jq\) constructed in the proof of Theorem~\ref{t:main}
belongs to \(\mathcal G\). The factorization through a complemented copy of \(\ell_1\) used for the square ideal in
\cite[Lemma~5.1]{N} gives, for every representable \(T=AB\),
\[
     T=(Aq)E(jB)\in\ideal{\{E\}},
\]
so \(\mathcal G=\ideal{\{E\}}\subseteq\I_n\) for every \(n\),
as \(E=E^n\in\I_n\). In particular, \(\pi(\I_n)=\I_n/\mathcal G\)
is closed. Since \(\pi\) is multiplicative and the span of products of \(n\) factors is dense in \(\I_n\),
\[
  \overline{\spanop\{\pi(T_1)\cdots\pi(T_n):T_j\in\D\}}
       =\pi(\I_n).
\]
Since \(\I_{n+1}+\mathcal G=\I_{n+1}\), the quotient norm gives
\[
 \dist\bigl(\pi(R^n),\pi(\I_{n+1})\bigr)
 =\inf_{\substack{W\in\I_{n+1}\\G\in\mathcal G}}\|R^n-W-G\|
 =\dist(R^n,\I_{n+1})=1 .
\]
Thus the closed powers of \(\D/\mathcal G\) decrease strictly at every step.
\end{proof}

\subsection{The distances of series in the separating operator}
Varopoulos used mutually singular spaces of convolution measures carried by translates of sums of an independent set to decompose the algebra of continuous measures \cite{VarDec}. See also \cite[preprint, Theorem~2.8]{G}. For the convolution operator associated with his Rajchman probability measure, Ohrysko obtained the sum of the absolute values of the coefficients as the norm of every absolutely summable series, including its constant term \cite[Corollary~5.1 and Remark~5.3]{Ohrysko}.
Here the sets \(S_k=kP\) separate the powers of \(R=C_\mu\). The symbol of every operator in \(\I_q\) vanishes on \(S_k\) for \(1\le k<q\). This gives the distance of each series in \(R\) to the whole ideal \(\I_q\).

\begin{cor}\label{cor:power-series-distance}
Let \(R=C_\mu\) be the positive contraction constructed in the proof of Theorem~\ref{t:main}. For \(a=(a_k)_{k\ge1}\in\ell_1(\N)\) over either scalar field, put \(T_a=\sum_{k\ge1}a_kR^k\). For every \(q\ge1\),
\begin{equation}\label{eq:power-series-distance}
          \dist(T_a,\I_q)=\sum_{1\le k<q}|a_k|.
\end{equation}
The map \(a\mapsto T_a\) is an isometric algebra isomorphism from \(\ell_1(\N)\), with convolution on the positive integers, onto \(\overline{\spanop\{R^k:k\ge1\}}\). Its image meets \(\I_q\) precisely in the image of the sequences supported on \(\{q,q+1,\ldots\}\).
\end{cor}
\begin{proof}
The defining series converges absolutely in operator norm, since \(\|R^k\|=1\). If a point belongs to both \(S_j\) and \(S_k\), its two representations as sums of points of \(P\) give an integral relation among the distinct points occurring in them. Independence of \(P\) forces each point to have the same multiplicity in both sums, so \(j=k\). Thus the compact sets \(S_k\) are pairwise disjoint, and \(\mu^{*k}\) is a probability measure carried by \(S_k\).

For \(k<q\) and \(W\in\I_q\), the inclusion \(\I_q\subseteq\I_{k+1}\) and \eqref{eq:symbol} give \(\sigma(W)|_{S_k}=0\). By continuity of \(\sigma\), the series \(\sigma(T_a)=\sum_{k\ge1}a_k\mu^{*k}\) converges in total variation. With \(E_q=\bigcup_{1\le k<q}S_k\), additivity of total variation on disjoint sets gives
\[
 \|T_a-W\|\ \ge\ \|\sigma(T_a-W)|_{E_q}\|
       =\left\|\sum_{1\le k<q}a_k\mu^{*k}\right\|
       =\sum_{1\le k<q}|a_k|.
\]
For the reverse inequality, take \(W=\sum_{k\ge q}a_kR^k\). Every term belongs to \(\I_k\subseteq\I_q\), and \(\I_q\) is closed. This also covers \(q=1\), when the sum on the right is empty.

Taking the supremum over \(q\) yields \(\|T_a\|\ge\|a\|_1\); the triangle inequality gives the reverse bound. Completeness and density of the finitely supported sequences identify the range with the indicated closed linear span. Absolute convergence allows the product \(T_aT_b\) to be grouped by total degree, giving
\(T_aT_b=T_{a*b}\), where
\((a*b)_k=\sum_{i+j=k,\ i,j\ge1}a_i b_j\).
Finally, \eqref{eq:power-series-distance} and closedness of \(\I_q\) give the asserted description of its intersection with the range.
\end{proof}

\bigskip

\appendix
\section{Chains of pairwise nonisomorphic ideals}\label{sec:chains}

Here a chain is any family linearly ordered by inclusion. The
underlying order can have dense intervals. The membership criterion of Subsection~\ref{sec:count} transfers inclusion chains of index sets to chains of ideals.
Proposition~\ref{count} bounds the multiplicity of each isomorphism type along such a chain.

\begin{prop}\label{prop:chains}
Under the hypotheses of Corollary~\ref{blockcriterion}, the family of closed ideals generated by subfamilies of \((x_\alpha)_{\alpha\in\Gamma}\) contains an inclusion chain of cardinality strictly greater than \(\cc\) whose members are nonzero, proper and pairwise nonisomorphic
as Banach spaces.
\end{prop}
\begin{proof}
For \(A\subseteq\Gamma\) put \(I_A=\ideal{\{x_\alpha:\alpha\in A\}}\). By \eqref{eq:separated},
\begin{equation}\label{eq:orderembedding}
 x_\alpha\in I_A\ \Longleftrightarrow\ \alpha\in A,\qquad
 I_A\subseteq I_B\ \Longleftrightarrow\ A\subseteq B .
\end{equation}
Fix distinct \(\alpha_0,\alpha_1\in\Gamma\) and put \(\Gamma_0=\Gamma\setminus\{\alpha_0,\alpha_1\}\). For
\(A\subseteq\Gamma_0\), the ideal \(I_{A\cup\{\alpha_0\}}\) contains \(x_{\alpha_0}\) and omits \(x_{\alpha_1}\), so this order embedding takes values in the nonzero proper ideals.

We use the binary-tree argument for \(\kappa<\ded(\kappa)\) recalled by Chernikov and Shelah \cite{CS}, here with \(\kappa=\cc\). Let \(\theta\) be the least cardinal with \(2^\theta>\cc\). Cantor's theorem gives \(\theta\le\cc\), and minimality gives \(2^{|\xi|}\le\cc\) for every ordinal \(\xi<\theta\). Hence the tree \(D=\bigcup_{\xi<\theta}\{0,1\}^{\xi}\) has at most \(\theta\cdot\cc=\cc\) nodes. Identify \(D\) with a subset of \(\Gamma_0\). For a branch \(b\in\{0,1\}^\theta\), define
\[
 A_b=\{s\in D:s^\frown\langle\tfrac12\rangle<_{\mathrm{lex}} b\},
\]
where the terminal symbol \(1/2\) lies strictly between \(0\) and \(1\). For \(b<_{\mathrm{lex}}b'\), let \(\xi\) be their first disagreement. Then \(A_b\subseteq A_{b'}\) and \(b|_\xi\in A_{b'}\setminus A_b\). By \eqref{eq:orderembedding}, the ideals \(I_{A_b\cup\{\alpha_0\}}\) form a chain of \(\lambda=2^\theta>\cc\) distinct nonzero proper ideals.

Let \(\nu\) be the number of isomorphism classes represented in this chain. By Proposition~\ref{count}, as applied in Corollary~\ref{blockcriterion},
\[
 \nu\le\lambda\le\nu\cdot\cc,\qquad \lambda>\cc .
\]
Since \(\lambda>\cc\), cardinal multiplication gives \(\nu=\lambda\). One representative from each class forms the required subchain.
\end{proof}

Having obtained one chain of cardinality greater than \(\cc\), we now ask how large such chains can be for the same family of generators.

\begin{rem}\label{rem:chainsup}
Under the hypotheses of Corollary~\ref{blockcriterion}, consider all ideals generated by nonempty proper subfamilies of the generators. The supremum of the cardinalities of chains of pairwise nonisomorphic
ideals in this family is \(\ded(\cc)\), the supremum of the
numbers of initial segments of linear orders of cardinality \(\cc\) \cite[Fact~1.1(2)]{CS}. A cut is determined by its lower initial segment; allowing the two endpoint segments leaves this supremum unchanged. Orders of size less than \(\cc\) may be extended at one
end to size \(\cc\) while retaining their initial segments. More generally, for any infinite cardinal \(\kappa\), \(\ded(\kappa)\) is the supremum of the sizes of inclusion chains in \(\mathcal P(\kappa)\). The initial segments of each linear order on \(\kappa\) form a chain in \(\mathcal P(\kappa)\), so the supremum of chain
cardinalities is at least \(\ded(\kappa)\). Conversely, a chain \(\mathcal L\subseteq\mathcal P(\kappa)\)
induces a preorder by
\[
 s\preceq t\quad\Longleftrightarrow\quad
   (\forall A\in\mathcal L)\,(t\in A\ \Longrightarrow\ s\in A).
\]
This preorder is total. If \(s\not\preceq t\) and \(t\not\preceq s\), two members of \(\mathcal L\) would separate \(s,t\) in opposite directions, contrary to their comparability. Equivalent points have identical membership in every \(A\in\mathcal L\). Order each equivalence class arbitrarily and retain the induced order between classes. Each \(A\in\mathcal L\) is downward closed in the resulting linear order on \(\kappa\), so distinct members give distinct initial segments. Since \(|\B(X)|\leq\cc\), a chain of ideals in \(\B(X)\) has cardinality at most \(\ded(\cc)\). For the reverse inequality, the map \(A\mapsto I_{A\cup\{\alpha_0\}}\) sends each chain in
\(\mathcal P(\Gamma_0)\) to a chain of nonzero proper ideals of the same cardinality, by \eqref{eq:orderembedding}. For any such chain of size \(>\cc\), Proposition~\ref{count} gives a subchain of the same size with one representative per isomorphism class. Such chains exist by Proposition~\ref{prop:chains}. Taking their supremum gives \(\ded(\cc)\).

For a strictly increasing well-ordered chain \((J_\xi)_{\xi<\delta}\) of closed ideals in \(\B(X)\) with \(X\) separable, choose \(T_\xi\in J_{\xi+1}\setminus J_\xi\) whenever \(\xi+1<\delta\). For \(\xi<\zeta\) these choices are distinct because \(T_\xi\in J_{\xi+1}\subseteq J_\zeta\) and \(T_\zeta\notin J_\zeta\). If \(\delta\) is infinite there are \(|\delta|\) such steps, while \(|\B(X)|\le\cc\). Thus \(|\delta|\le\cc\). Johnson and Schechtman \cite[Remark~2.4(2)]{JS}
and Schechtman \cite[Remark~6.5(2)]{S} give the bound \(\cc\) for an arbitrary inclusion chain. For chains in this general sense, Proposition~\ref{prop:chains} gives counterexamples. Indeed, the order embedding in the proof of \cite[Corollary~2.3]{JS} takes the inclusion chain constructed above to one of the same cardinality
in their examples. The supremum calculation does not require any chain to attain \(\ded(\cc)\).
\end{rem}

For \(1<p<2\), the families generating small and large ideals on \(X_p\) and on \(Z_p\) in Subsection~\ref{sec:refl} each satisfy the hypotheses
of Proposition~\ref{prop:chains} and Remark~\ref{rem:chainsup}. For \(2<p<\infty\), taking adjoints transfers the chains at the conjugate exponent and preserves the Banach-space isomorphism types.

For the Walsh families on \(X_1\) and \(C[0,1]\), Corollary~\ref{distance} and Proposition~\ref{prop:continuousdistance}, respectively, show that the separation condition \eqref{eq:separated} holds on the almost disjoint index family \(\Gamma\).
Proposition~\ref{prop:chains} and Remark~\ref{rem:chainsup} therefore apply to both families. Their respective factorizations through
\(\ell_1\hookrightarrow\ell_2\) and \(\ell_2\hookrightarrow c_0\) give finite strict singularity throughout these chains by Corollary~\ref{cor:fss-factor}.

\

\noindent{\bf AI Statement.}The authors became interested in questions about ideals in algebras of bounded linear operators and began reading the relevant literatures from 2023 May. During the preparation of this paper, the authors used AI tools to assist in developing the proof strategies, and improve the language and exposition. GPT-6 Astra and GPT-6.2 Astra were heavily used to complete the proofs. Suggestions from these AI interactions were subsequently examined, reformulated, incorporated into the manuscript and independently verified by the authors. The authors take full responsibility for all mathematical content in the final manuscript.

\end{document}